\documentclass[12pt,a4paper,reqno]{amsart}

\usepackage[utf8]{inputenc}
\usepackage[T1]{fontenc}
\usepackage{lmodern}
\usepackage{amssymb}
\usepackage{float}
\usepackage[a4paper,margin=1.2in]{geometry}
\usepackage[colorlinks=true,linkcolor=blue,citecolor=blue,urlcolor=blue]{hyperref}
\hypersetup{
  pdftitle={Simultaneous determination of an unbounded potential and a Robin coefficient from incomplete boundary spectral data},
  pdfauthor={Abdelmalek Metidji and Yacine Mokhtari},
  pdfsubject={Inverse spectral problems for Schrödinger operators with Robin boundary conditions},
  pdfkeywords={Borg--Levinson theorem, boundary spectral data, Robin coefficient, unbounded potential}
}

\theoremstyle{plain}
\newtheorem{theorem}{Theorem}[section]
\newtheorem{lemma}[theorem]{Lemma}
\newtheorem{proposition}[theorem]{Proposition}
\newtheorem{corollary}[theorem]{Corollary}
\theoremstyle{remark}
\newtheorem{remark}[theorem]{Remark}
\numberwithin{equation}{section}

\newcommand{\RR}{\mathbb{R}}
\newcommand{\CC}{\mathbb{C}}
\newcommand{\NN}{\mathbb{N}}
\newcommand{\Sp}{\mathbb{S}^{n-1}}
\newcommand{\fra}{\mathfrak{a}}
\newcommand{\frb}{\mathfrak{b}}
\newcommand{\dd}{\mathrm{d}}
\newcommand{\tq}{\widetilde{q}}
\newcommand{\tal}{\widetilde{\alpha}}
\newcommand{\tA}{\widetilde{A}}
\newcommand{\tfra}{\widetilde{\fra}}
\newcommand{\tfrb}{\widetilde{\frb}}
\newcommand{\tla}{\widetilde{\lambda}}
\newcommand{\tphi}{\widetilde{\phi}}
\newcommand{\tpsi}{\widetilde{\psi}}
\newcommand{\tu}{\widetilde{u}}
\newcommand{\tv}{\widetilde{v}}
\newcommand{\tw}{\widetilde{w}}
\newcommand{\es}{e_\tau^\sharp}
\newcommand{\abs}[1]{\lvert #1\rvert}
\newcommand{\Abs}[1]{\Bigl\lvert #1\Bigr\rvert}
\newcommand{\norm}[1]{\lVert #1\rVert}
\newcommand{\ps}[2]{\langle #1,#2\rangle}
\DeclareMathOperator{\re}{Re}

\DeclareMathOperator{\im}{Im}

\begin{document}

\title[Determination of a potential and a Robin coefficient]{Simultaneous
determination of an unbounded potential and a Robin coefficient from
incomplete boundary spectral data}

\author{Abdelmalek Metidji}
\thanks{\raggedright Abdelmalek Metidji (corresponding author), Aix Marseille Univ,
Univ Toulon, CNRS, CPT, Marseille, France.
\href{mailto:abdelmalek.metidji@univ-amu.fr}{\texttt{abdelmalek.metidji@univ-amu.fr}}.}
\author{Yacine Mokhtari}
\thanks{\raggedright Yacine Mokhtari, Research Center in Applied Mathematics, Sidi Abdellah
Scientific Hub, Mahelma, Algiers, Algeria.
\href{mailto:mokhtari.yacine@crma.dz}{\texttt{mokhtari.yacine@crma.dz}}.}


\begin{abstract}
We study the Robin realization of $-\Delta+q$ on a bounded $C^{1,1}$
domain $\Omega\subset\RR^n$, $n\geq3$, where neither the real potential
$q\in L^{n/2}(\Omega)$ nor the real Robin coefficient
$\alpha\in L^s(\partial\Omega)$, $s\geq n-1$, is assumed to be bounded or of
one sign. Two such pairs $(q,\alpha)$ and $(\tq,\tal)$ are compared
through their eigenvalues $\lambda_k$ and $\tla_k$, ordered with
multiplicity, and the Dirichlet traces of orthonormal eigenfunctions with
the same index. First, if $\lambda_k-\tla_k=O(\lambda_k^{1/2})$, then on
any relatively open subset of $\partial\Omega$ where the paired trace
differences are square summable, $\alpha-\tal$ lies between $1/\pi$ times the lower and upper limits of
$\lambda_k^{-1/2}(\lambda_k-\tla_k)$; in particular, $\alpha$ is identified
there when $\lambda_k-\tla_k=o(\lambda_k^{1/2})$. If $q-\tq\in L^n(\Omega)$
and $\alpha-\tal$ is bounded, square summability on the whole boundary
alone identifies the Robin coefficient. Second, under square summability on
the whole boundary, $q$ and $\alpha$ are determined when
$\lambda_k-\tla_k\to0$, even if finitely many indexed eigenpairs are
unknown. Third, under the same summability, when $\lambda_k-\tla_k$ is
bounded, the Fourier transform of $q-\tq$ is bounded by $\abs{\Omega}$
times $\limsup\abs{\lambda_k-\tla_k}$, with optimal constant. This yields
H\"older stability for $q$ in $H^{-1}(\Omega)$, with exponent $2/n$ under
an a priori bound on $q-\tq$ in $L^{\max(2,n/2)}(\Omega)$, and $1/2$ under
a bound in $L^{3/2}(\Omega)$ when $n=3$. The proofs use Robin-to-Dirichlet
maps at negative spectral parameters, the limit spectral measure of
oscillatory boundary tests, and Isozaki's solutions averaged over
frequencies.
\end{abstract}

\maketitle

\section{Introduction}\label{sec:intro}

In heat transfer, a Robin condition models the exchange with the
surroundings through the coefficient $\alpha$, while the potential $q$ can
describe a spatially varying reaction. For a prescribed Robin coefficient,
fixed-time boundary measurements for the heat equation and for
time-fractional diffusion--wave equations determine the spectrum and the
eigenfunction traces on the union of overlapping excitation and
observation regions \cite[Theorem~1.3 and Remark~1.4(v)]{MM26}, which
motivates asking what such data determine when both $q$ and $\alpha$ are
unknown.

We determine $q$ and $\alpha$ from the eigenvalues and Dirichlet traces of
normalized eigenfunctions of a single Robin realization. For smooth
coefficients on a smooth domain, joint recovery from data that coincide
for all but finitely many indices goes back to Kachalov and Kurylev
\cite{KK96}. We allow unbounded coefficients, data that are only
asymptotically close, and a local observation for $\alpha$. We first
bound the difference of two Robin coefficients pointwise on the observed
part of the boundary, in terms of the normalized eigenvalue differences. With traces on the whole
boundary, an oscillatory integral identity then yields uniqueness and
stability for $q$.

Compared with \cite{CMS24,CMS26}, where the Robin coefficient is
prescribed, the new points are the following: the Robin coefficient is
unknown and is determined first, from asymptotic data and locally on the
observed part of the boundary; it may lie in the critical class
$L^{n-1}(\Gamma)$; the potential may lie in $L^{3/2}(\Omega)$ when $n=3$;
and the Fourier bound for the potential has the optimal constant
$\abs\Omega$ and does not depend on the size of the trace differences.

\subsection{The Robin Laplacian}\label{sec:robin}

Let $\Omega$ be a bounded domain of $\RR^n$, $n \geq 3$, with $C^{1,1}$ boundary
$\Gamma$. We denote by $\nu$ the outward unit normal vector field to $\Gamma$
and by $\dd\sigma$ the surface measure on $\Gamma$. We use the variational
framework of \cite{CMS24}, which we recall while keeping track of the
constants. Throughout, $C$ denotes a generic positive constant which may
change from line to line.

Let $H := L^2(\Omega)$ and $V := H^1(\Omega)$ be endowed with their usual scalar
products and norms, the scalar product of $H$ being denoted by
$(\cdot,\cdot)$. Put $p := 2n/(n+2)$ and let $p^* := 2n/(n-2)$ be its conjugate
exponent, in such a way that $V$ is continuously embedded in $L^{p^*}(\Omega)$;
we denote by $C_S$ the norm of this embedding. We write
\[
\ps{f}{h}_\Gamma := \int_\Gamma f\, \overline{h}\, \dd\sigma,
\quad f,\, h \in L^2(\Gamma),
\]
and $\gamma u:=u_{|\Gamma}$ for the trace of $u\in V$. We shall use the trace
estimates
\begin{equation}\label{eq:trace}
\norm{\gamma u}_{L^2(\Gamma)}\leq C_\Omega\norm{u}_V,\qquad
\norm{\gamma u}_{L^{2(n-1)/(n-2)}(\Gamma)}\leq C_\Omega\norm{u}_V,
\qquad u\in V,
\end{equation}
the second one following from the continuity of the trace from $V$ into
$H^{1/2}(\Gamma)$ and the Sobolev embedding on the $(n-1)$-dimensional
manifold $\Gamma$, and the interpolation trace inequality
\cite[Theorem~1.5.1.10]{Gri85}: there exists $C_\Gamma>0$, depending only on
$\Omega$, such that
\begin{equation}\label{eq:gris}
\norm{v_{|\Gamma}}_{L^2(\Gamma)}^2
\leq C_\Gamma \left( \varepsilon^{1/2} \norm{\nabla v}_{L^2(\Omega)^n}^2
+ \varepsilon^{-1/2} \norm{v}_H^2 \right),
\quad v \in V,\ \varepsilon \in (0,1).
\end{equation}

For $q\in L^{n/2}(\Omega,\RR)$ and a Robin coefficient in the class
\begin{equation}\label{eq:alpha}
\alpha\in L^s(\Gamma,\RR),\qquad s\in[n-1,\infty),
\end{equation}
which contains $L^\infty(\Gamma,\RR)$ since $\Gamma$ is bounded,
we consider the sesquilinear form
\begin{equation}\label{eq:form}
\fra(u,v) := \int_\Omega \nabla u \cdot \nabla \overline{v}\, \dd x
+ \int_\Omega q u \overline{v}\, \dd x
+ \int_\Gamma \alpha u \overline{v}\, \dd\sigma, \quad u,\, v \in V.
\end{equation}
Put $s':=s/(s-1)$. Since $s\geq n-1$, we have $2s'\leq2(n-1)/(n-2)$. Hence
H\"older's inequality, with $2/n+2/p^*=1$ and $1/s+1/s'=1$, the Sobolev
embedding and \eqref{eq:trace} show that $\fra$ is continuous on $V\times V$
and that, for every $\beta\in L^s(\Gamma)$,
\begin{equation}\label{eq:bdry-cont}
\Abs{\int_\Gamma \beta\,(\gamma u)\,\overline{\gamma v}\,\dd\sigma}
\leq C_{\Omega,s}\norm\beta_{L^s(\Gamma)}\norm u_V\norm v_V,\qquad u,v\in V.
\end{equation}

\smallskip
\noindent\textit{Coercivity.} We show in
Section~\ref{sec:coer} that there exists $\lambda^*=\lambda_{q,\alpha}^*\geq1$
such that
\begin{equation}\label{eq:coer}
\fra(u,u) + \lambda^* \norm{u}_H^2 \geq \tfrac12 \norm{u}_V^2, \qquad u \in V.
\end{equation}

\smallskip
\noindent\textit{The operator.} Let $V^*$ be the anti-dual of $V$ and identify
$H$ with a subspace of $V^*$ by $\ps{f}{v}_{V^*,V}=(f,v)$ for $f\in H$ and
$v\in V$. Write $J:V\to V^*$ for the induced inclusion and let
$\mathcal A:V\to V^*$ be given by $\ps{\mathcal A u}{v}_{V^*,V}=\fra(u,v)$.
The form is Hermitian because $q$ and $\alpha$ are real, and
$\mathcal A+\lambda^*J$ is coercive by \eqref{eq:coer}. Its realization $A$
in $H$ is the restriction
\[
D(A)=\{u\in V:\mathcal A u\in H\},\qquad Au=\mathcal A u\quad(u\in D(A)).
\]
The representation theorem for closed forms and the compact embedding
$V\hookrightarrow H$ show that $A$ is self-adjoint with compact resolvent
\cite[Theorem~2.37]{McL00}. Its spectrum consists of eigenvalues
$\lambda_k$, $k \in \NN := \{1,2,\ldots\}$, arranged in non-decreasing order and
repeated with the (finite) multiplicity,
\[
-\lambda^* < \lambda_1 \leq \lambda_2 \leq \cdots \leq \lambda_k \leq \cdots,
\qquad \lim_{k \to \infty} \lambda_k = +\infty,
\]
and there exists an orthonormal basis $\{\phi_k,\ k \in \NN\}$ of $H$, made of
eigenfunctions $\phi_k \in V$ of $A$, i.e.
\begin{equation}\label{eq:eig}
\fra(\phi_k,v) = \lambda_k (\phi_k,v), \quad v \in V,\ k \in \NN.
\end{equation}
For $u\in D(A)$, we have $Au=-\Delta u+qu$ in the sense of distributions,
and $\partial_\nu u+\alpha u_{|\Gamma}=0$ in $H^{-1/2}(\Gamma)$, the normal
derivative being defined by Green's formula \cite[Section~1.2]{CMS24}. We
write
\[
\psi_k := \phi_{k|\Gamma}, \quad k \in \NN,
\]
and call $(\lambda_k,\psi_k)_{k\in\NN}$ the boundary spectral data of
$A$.

\subsection{Uniqueness}\label{sec:results}

Let $\tq\in L^{n/2}(\Omega,\RR)$ and let $\tal\in L^s(\Gamma,\RR)$ satisfy
\eqref{eq:alpha}. Tildes denote the objects obtained by replacing
$(q,\alpha)$ by $(\tq,\tal)$, and we write $\rho:=q-\tq$. Both forms
satisfy \eqref{eq:coer}. In the sequel we use the common shift
$\lambda^*:=\max\{\lambda_{q,\alpha}^*,\lambda_{\tq,\tal}^*\}$.

All spectral comparisons below use the eigenvalues in non-decreasing
order with multiplicity, and we call the differences
$\lambda_k-\tla_k$ between eigenvalues of the same index the eigenvalue
gaps. The conditions on traces are understood for some
choice of orthonormal eigenbases $(\phi_k)_{k\in\NN}$ and
$(\tphi_k)_{k\in\NN}$. The choice includes the phases of simple
eigenfunctions and the bases within multiple eigenspaces. When finitely
many pairs are omitted, the remaining data retain their original indices
with multiplicity.

\begin{theorem}\label{thm:main}
Let $q,\tq\in L^{n/2}(\Omega,\RR)$ and $\alpha,\tal\in L^s(\Gamma,\RR)$, with
$n\geq3$ and $s\geq n-1$. Assume that
\begin{equation}\label{eq:hyp}
\lim_{k \to \infty} (\lambda_k - \tla_k) = 0
\quad \text{and} \quad
\sum_{k\geq 1}\norm{\psi_k-\tpsi_k}_{L^2(\Gamma)}^2 < \infty.
\end{equation}
Then $q=\tq$ almost everywhere in $\Omega$ and $\alpha=\tal$ almost
everywhere on $\Gamma$.
\end{theorem}

Equality of the two paired data sequences from a common index onward
implies \eqref{eq:hyp}.

\begin{corollary}\label{cor:incomplete}
Let $q$, $\tq$, $\alpha$ and $\tal$ be as in Theorem~\ref{thm:main}. If, for
some $\ell\in\NN$,
\[
(\lambda_k,\psi_k) = (\tla_k,\tpsi_k) \quad \text{for all } k \geq \ell,
\]
then $q=\tq$ almost everywhere in $\Omega$ and $\alpha=\tal$ almost
everywhere on $\Gamma$.
\end{corollary}

\begin{remark}\label{rem:main}
\begin{enumerate}
\item[\textup{(i)}] Both conditions in \eqref{eq:hyp} concern the
paired tails of the data. The trace of each retained eigenfunction is
taken on all of $\Gamma$. Applied to $q$ and $\tq+a$, $a\in\RR$, whose
eigenpairs are $(\tla_k+a,\tphi_k)$, Theorem~\ref{thm:main} shows that
$\lambda_k-\tla_k\to a$ and square-summable trace differences imply
$\alpha=\tal$ and $q-\tq=a$.
\item[\textup{(ii)}] When $\alpha = \tal$ is known, the uniqueness of $q$ was
established in \cite[Theorem~1.1]{CMS24}, for $\alpha\in L^\infty(\Gamma)$
and $q,\tq\in L^r(\Omega)$ with $r=n/2$ if $n\geq4$ and $r>3/2$ if $n=3$,
under the assumption that
$\lambda_k = \tla_k$ for all $k \geq \ell$ and $\psi_k = \tpsi_k$ for all
$k \geq 1$, and in \cite[Corollary~1.2]{CMS26}, for
$\alpha\in L^s(\Gamma)$ with $s>n-1$ and
$q,\tq\in L^{\max(2,n/2)}(\Omega)$, when
$\lim_{k \to \infty} (\lambda_k - \tla_k) = 0$ and $\psi_k = \tpsi_k$ for all
$k \geq 1$. The case where finitely many traces $\psi_k$ are unknown was
treated in \cite[Corollary~1.4]{CMS26} under additional regularity,
geometric and sign assumptions. The
Neumann traces $\partial_\nu\phi_k=-\alpha\psi_k$ depend on the unknown
$\alpha$, which is why the data consist of Dirichlet traces.
\end{enumerate}
\end{remark}

The Robin coefficient can be estimated, and identified, under weaker
spectral hypotheses, and from traces on a part of the boundary only.
For the comparisons below we use the discrepancies
\begin{equation}\label{eq:fulldiscrepancies}
\delta_\lambda:=\sup_{k\geq1}\abs{\lambda_k-\tla_k},
\qquad
\delta_\psi:=\left(\sum_{k\geq1}
  \norm{\psi_k-\tpsi_k}_{L^2(\Gamma)}^2\right)^{1/2},
\end{equation}
and the normalized asymptotic eigenvalue gaps
\begin{equation}\label{eq:delta-half}
\begin{gathered}
\delta_{1/2}^+:=\limsup_{k\to\infty}\frac{\lambda_k-\tla_k}{\lambda_k^{1/2}},\qquad
\delta_{1/2}^-:=\liminf_{k\to\infty}\frac{\lambda_k-\tla_k}{\lambda_k^{1/2}},\\
\delta_{1/2}:=\limsup_{k\to\infty}\frac{\abs{\lambda_k-\tla_k}}{\lambda_k^{1/2}},
\end{gathered}
\end{equation}
which are well defined since $\lambda_k>0$ for $k$ large. Thus
$\delta_{1/2}=\max\{\delta_{1/2}^+,-\delta_{1/2}^-\}\in[0,\infty]$, and
$\delta_{1/2}<\infty$ exactly when $\delta_{1/2}^\pm$ are finite.

\begin{theorem}[Local two-sided bounds and identification of the Robin coefficient]\label{thm:robin-local}
Let $q$, $\tq$, $\alpha$ and $\tal$ be as in Theorem~\ref{thm:main}, and let
$\Gamma_0$ be a nonempty relatively open subset of $\Gamma$. Assume that
\begin{equation}\label{eq:robin-hyp}
\sum_{k\geq1}
\norm{\psi_k|_{\Gamma_0}-\tpsi_k|_{\Gamma_0}}_{L^2(\Gamma_0)}^2<\infty
\quad\text{and}\quad\delta_{1/2}<\infty.
\end{equation}
Then
\begin{equation}\label{eq:robin-stab}
\frac{\delta_{1/2}^-}{\pi}\leq\alpha-\tal\leq\frac{\delta_{1/2}^+}{\pi}
\quad\text{almost everywhere on }\Gamma_0 .
\end{equation}
In particular, $\alpha-\tal\in L^\infty(\Gamma_0)$ with
$\norm{\alpha-\tal}_{L^\infty(\Gamma_0)}\leq\delta_{1/2}/\pi$, and
if $\lambda_k-\tla_k=o(\lambda_k^{1/2})$ as $k\to\infty$, then $\alpha=\tal$
almost everywhere on $\Gamma_0$.
\end{theorem}

The boundedness of $\alpha-\tal$ on $\Gamma_0$ is a conclusion, not an
assumption. The constant $1/\pi$ is given by the limit spectral measure
of the boundary tests used in the proof (Lemma~\ref{lem:robin-measure}),
which does not depend on the coefficients.

\begin{corollary}[Identification of the Robin coefficient]\label{cor:robin}
Let $q$, $\tq$, $\alpha$ and $\tal$ be as in Theorem~\ref{thm:main}, and
assume that $\delta_\psi<\infty$. If $\delta_{1/2}<\infty$, then
\eqref{eq:robin-stab} holds almost everywhere on $\Gamma$. In particular,
$\alpha=\tal$ almost everywhere on $\Gamma$ when
$\lambda_k-\tla_k=o(\lambda_k^{1/2})$ as $k\to\infty$, and hence when
$\delta_\lambda$ is finite. If moreover $q-\tq\in L^n(\Omega)$, then
$\alpha=\tal$ almost everywhere on $\Gamma$ as soon as
$\delta_{1/2}<\infty$. In particular, if $q-\tq\in L^n(\Omega)$ and
$\alpha-\tal\in L^\infty(\Gamma)$, then $\delta_\psi<\infty$ alone implies
$\alpha=\tal$ almost everywhere on $\Gamma$.
\end{corollary}

\begin{remark}\label{rem:robin}
\begin{enumerate}
\item[\textup{(i)}] No a priori bound on the coefficients is needed in
\eqref{eq:robin-stab}, and the value of the series in
\eqref{eq:robin-hyp} does not enter. Since $\delta_{1/2}^\pm$ are
asymptotic quantities and not a distance between the data,
\eqref{eq:robin-stab} is not a stability estimate in the usual sense; its
main use is the identification of $\alpha$ when
$\lambda_k-\tla_k=o(\lambda_k^{1/2})$. If the series in
\eqref{eq:robin-hyp} converges, $q-\tq\in L^n(\Omega)$ and
$\alpha-\tal\in L^\infty(\Gamma)$, then $\delta_{1/2}<\infty$ by
Proposition~\ref{prop:gap} below, and \eqref{eq:robin-stab} gives
$\norm{\alpha-\tal}_{L^\infty(\Gamma_0)}\leq
\frac{2}{\pi}\norm{\alpha-\tal}_{L^\infty(\Gamma)}$.
Thus, for such pairs, the restricted trace differences can be square
summable only if the essential supremum of $\abs{\alpha-\tal}$ over
$\Gamma_0$ is at most $2/\pi$ times that over $\Gamma$, and $\alpha=\tal$
when $\Gamma_0=\Gamma$ (Corollary~\ref{cor:robin}). The quantitative
content of \eqref{eq:robin-stab} therefore concerns proper subsets
$\Gamma_0$, or pairs for which $q-\tq\notin L^n(\Omega)$ or
$\alpha-\tal\notin L^\infty(\Gamma)$.
\item[\textup{(ii)}] The bounds \eqref{eq:robin-stab} also carry sign
information: under \eqref{eq:robin-hyp}, if $\lambda_k\geq\tla_k$ for all
large $k$, then $\alpha\geq\tal$ almost everywhere on $\Gamma_0$. The eigenvalues in \eqref{eq:delta-half} are those
of the operators on the whole domain, and the potentials may differ near
$\Gamma_0$; the conclusion is local because the solutions used in the
proof concentrate in a boundary layer of width $t^{-1}$ near $\Gamma_0$
(Lemma~\ref{lem:robin-layer}).
\end{enumerate}
\end{remark}

The recovery and stability results for the interior potential below use
the traces on the entire boundary.

\subsection{Stability for the potential}\label{sec:stab}

Let $\rho^0$ denote the zero extension to $\RR^n$ of
$\rho=q-\tq\in L^{n/2}(\Omega)$. Its Fourier transform is
\[
\widehat{\rho^0}(\xi)=\int_\Omega \rho(x)e^{-i\xi\cdot x}\,\dd x,
\qquad \xi\in\RR^n.
\]
The Sobolev embedding gives $\rho^0\in H^{-1}(\RR^n)$. We define the
$H^{-1}(\Omega)$ norm by duality with $H_0^1(\Omega)$ equipped with the
inherited $H^1(\Omega)$ norm. Extension by zero of test functions gives
\begin{equation}\label{eq:norms}
\norm{\rho}_{H^{-1}(\Omega)}\leq\norm{\rho^0}_{H^{-1}(\RR^n)}.
\end{equation}
For $r\in[n/2,\infty)$, set
\begin{equation}\label{eq:theta}
\theta :=
\begin{cases}
0 & \text{if } n\geq4 \text{ or } r\geq2,\\[2pt]
3/r-3/2 & \text{if } n=3 \text{ and } 3/2\leq r<2,
\end{cases}
\end{equation}
and write
\begin{equation}\label{eq:stabexp}
b:=\frac{2(1-\theta)}{n-2\theta}.
\end{equation}
Note that $\theta=0$ exactly when $r\geq\max(2,n/2)$. In particular,
$b=2/n$ when $\theta=0$ and $b=1/2$ at the three-dimensional endpoint
$r=3/2$.

Define the asymptotic eigenvalue discrepancy by
\[
\delta:=\limsup_{k\to\infty}\abs{\lambda_k-\tla_k}.
\]

\begin{theorem}[Stability for the potential]\label{thm:stab}
Let $q$, $\tq$, $\alpha$ and $\tal$ be as in Theorem~\ref{thm:main}, and
assume that, for some $M>0$ and $r\in[n/2,\infty)$,
\begin{equation}\label{eq:apriori}
\norm{q-\tq}_{L^r(\Omega)}\leq M .
\end{equation}
With $\delta_\psi$ as in \eqref{eq:fulldiscrepancies}, assume moreover that
\begin{equation}\label{eq:hyp2}
\delta<\infty\quad\text{and}\quad\delta_\psi<\infty.
\end{equation}
Then $\alpha=\tal$ almost everywhere on $\Gamma$, and
\begin{equation}\label{eq:stab1}
\sup_{\xi\in\RR^n}\abs{\widehat{\rho^0}(\xi)}
\leq \abs{\Omega}\delta
\end{equation}
and
\begin{equation}\label{eq:stab2}
\norm{\rho}_{H^{-1}(\Omega)}
\leq\norm{\rho^0}_{H^{-1}(\RR^n)}
\leq C M^{1-b}\delta^b.
\end{equation}
The Fourier bound \eqref{eq:stab1} has optimal constant $\abs{\Omega}$,
and $C$ in \eqref{eq:stab2} depends only on $n$, $\Omega$ and $r$.
\end{theorem}

\begin{remark}\label{rem:stab}
\begin{enumerate}
\item[\textup{(i)}] The constants in \eqref{eq:stab1} and \eqref{eq:stab2}
are independent of $\delta_\psi$, of the Robin coefficients, and of the
coercivity shift $\lambda^*$. The latter is not controlled by
$\norm{q}_{L^{n/2}(\Omega)}$: if $x_0\in\Omega$, $0\leq\chi_0\in
C_c^\infty(\RR^n)$, $v\in C_c^\infty(\RR^n)$ and $c_0>0$ satisfy
$\int\abs{\nabla v}^2\,\dd x<c_0\int\chi_0\abs v^2\,\dd x$, then, for small
$\varepsilon>0$, the potential
$q_\varepsilon:=-c_0\varepsilon^{-2}\chi_0((\cdot-x_0)/\varepsilon)$ has the
fixed $L^{n/2}(\Omega)$ norm $c_0\norm{\chi_0}_{L^{n/2}(\RR^n)}$, while the
Rayleigh quotient of $v((\cdot-x_0)/\varepsilon)$ is $\varepsilon^{-2}$
times a fixed negative number, for any $\alpha$.
\item[\textup{(ii)}] For a prescribed
Robin coefficient and $q,\tq\in L^{\max(2,n/2)}(\Omega)$,
\cite[Theorems~1.1 and~1.3]{CMS26} give the exponent $2/(n+2)$ when all
traces coincide, or when trace tails coincide under additional
regularity, geometric and sign assumptions. On this class, $\theta=0$ and
\eqref{eq:stab2} gives $2/n$, which also follows from their intermediate
bound $\sup\abs{\widehat{\rho^0}}\leq C\delta$ \cite[Section~3.1]{CMS26}
by keeping the weight $(1+\abs\xi^2)^{-1}$ in the low-frequency integral,
as in Lemma~\ref{lem:split}.
\item[\textup{(iii)}] Let $\delta^+$ and $\delta^-$ be the upper and lower
limits of $\lambda_k-\tla_k$, and $a:=(\delta^++\delta^-)/2$. Applying
the Fourier bound of Proposition~\ref{prop:asym-fourier}, which needs no a
priori bound, to $q$ and $\tq+a$, whose eigenpairs are
$(\tla_k+a,\tphi_k)$, gives
\[
\sup_{\xi\in\RR^n}\abs{\widehat{\rho^0}(\xi)-a\,\widehat{\mathbf 1_\Omega}(\xi)}
\leq\frac{\abs\Omega(\delta^+-\delta^-)}{2},
\]
and in particular, taking $\xi=0$,
\[
\delta^-\leq\frac{1}{\abs\Omega}\int_\Omega\rho\,\dd x\leq\delta^+ .
\]
\end{enumerate}
\end{remark}

Table~\ref{tab:results} summarizes the main results. In all of them,
$\alpha,\tal\in L^s(\Gamma,\RR)$ with $s\geq n-1$, and
$q,\tq\in L^{n/2}(\Omega,\RR)$; in Theorem~\ref{thm:stab}, the difference of
the potentials is moreover bounded by $M$ in $L^r(\Omega)$, $r\geq n/2$.

\begin{table}[H]
\centering
\renewcommand{\arraystretch}{1.35}
\small
\begin{tabular}{|l|c|c|c|}
\hline
Result & Gaps $\lambda_k-\tla_k$ & Trace differences & Conclusion\\
\hline
Thm.~\ref{thm:main} & $\to0$ & $\delta_\psi<\infty$ &
$q=\tq$, $\alpha=\tal$\\
Cor.~\ref{cor:incomplete} & $0$ for $k\geq\ell$ & $0$ for $k\geq\ell$ &
$q=\tq$, $\alpha=\tal$\\
Thm.~\ref{thm:robin-local} & $O(\lambda_k^{1/2})$ &
square summable on $\Gamma_0$ &
$\delta_{1/2}^-/\pi\leq\alpha-\tal\leq\delta_{1/2}^+/\pi$ on $\Gamma_0$\\
Cor.~\ref{cor:robin} & $o(\lambda_k^{1/2})$ & $\delta_\psi<\infty$ &
$\alpha=\tal$\\
Cor.~\ref{cor:robin} & $O(\lambda_k^{1/2})$ & $\delta_\psi<\infty$ &
$\alpha=\tal$ if $\rho\in L^n$\\
Cor.~\ref{cor:robin} & none & $\delta_\psi<\infty$ &
$\alpha=\tal$ if $\rho\in L^n$, $\alpha-\tal\in L^\infty$\\
Thm.~\ref{thm:stab} & bounded & $\delta_\psi<\infty$ &
$\alpha=\tal$, $\norm{\rho}_{H^{-1}(\Omega)}\leq CM^{1-b}\delta^b$\\
\hline
\end{tabular}

\vspace{4pt}
\caption{Summary of the main results, with $\rho=q-\tq$.}
\label{tab:results}
\end{table}

\subsection{On the assumptions on the eigenvalues}\label{sec:eigass}

Finiteness of $\delta$ is equivalent to finiteness of $\delta_\lambda$.
For $\alpha=\tal$, the min--max principle gives
$\delta_\lambda\leq\norm{q-\tq}_{L^\infty(\Omega)}$
\cite[Remark~1.1~(iii)]{CMS24}. The following proposition allows a
difference in the Robin coefficients.

\begin{proposition}\label{prop:gap}
Let $q$, $\tq$, $\alpha$ and $\tal$ be as in Theorem~\ref{thm:main}, and
assume that $q-\tq\in L^n(\Omega)$ and $\alpha - \tal \in L^\infty(\Gamma)$.
Then the normalized asymptotic gap $\delta_{1/2}$ in \eqref{eq:delta-half}
satisfies
\begin{equation}\label{eq:gap-sharp}
\delta_{1/2}\leq2\norm{\alpha-\tal}_{L^\infty(\Gamma)} .
\end{equation}
\end{proposition}

\begin{remark}\label{rem:gap}
\begin{enumerate}
\item[\textup{(i)}] If $q-\tq$ and $\alpha-\tal$ are bounded and
$\delta_\psi<\infty$, Corollary~\ref{cor:robin} gives $\alpha=\tal$, and
the bound recalled above shows that \eqref{eq:stab1} holds with
$\delta\leq\norm{q-\tq}_{L^\infty(\Omega)}$, with no assumption on the
eigenvalues.
\item[\textup{(ii)}] When $\alpha\ne\tal$, \eqref{eq:gap-sharp} allows
gaps of order $\lambda_k^{1/2}$; we know no pair for which this order is
attained. In the model case $q=\tq=0$, $\alpha=a>0$
constant and $\tal=0$, the gaps are the Robin--Neumann differences. Their
Ces\`aro mean converges to $2a\abs{\partial\Omega}/\abs{\Omega}$ on bounded
Lipschitz domains \cite[Corollary~3]{LF25}, and they are of order at most
$(\lambda_k^D)^{1/3}$ for smooth domains, $\lambda_k^D$ being the $k$-th
Dirichlet eigenvalue \cite[Theorem~1.4 and Section~1.5]{RWY21}, hence
$o(\lambda_k^{1/2})$ by Weyl's law. Since $\alpha-\tal=a$ everywhere,
Remark~\ref{rem:robin}(i) shows that, for any nonempty relatively open
$\Gamma_0\subset\Gamma$ and any choice of eigenbases, the restricted trace
differences are never square summable.
\end{enumerate}
\end{remark}

\subsection{Existing literature}\label{sec:biblio}

The one-dimensional inverse spectral problem goes back to Borg
\cite{Borg46}, Levinson \cite{Lev49}, and Gel'fand and Levitan \cite{GL51}.
Multidimensional uniqueness for the Dirichlet problem was established by
Nachman, Sylvester and Uhlmann \cite{NSU88} and by Novikov \cite{Nov88}.
Isozaki proved that finitely many Dirichlet spectral data may be omitted
\cite{Iso91}. Alessandrini and Sylvester studied stability \cite{AS90},
and subsequent results used asymptotic spectral data \cite{CS13,KKS15}. For
unbounded potentials, see \cite{BKMS24,KS25,PS02,Poh18}. The survey
\cite{Soc20} gives further background.

For the Robin problem, the uniqueness of a smooth bounded potential from
complete boundary spectral data, for a fixed smooth Robin coefficient, goes back to
\cite{NSU88}; see \cite[Section~1.3]{CMS24}.
The argument in \cite[Theorem~1]{Smi15} concerns data with all traces
available and finitely many eigenvalues omitted. More recently, \cite{CMS24}
and \cite{CMS26} established uniqueness and stability results for unbounded
potentials with a prescribed Robin coefficient. The estimate in
\cite[Theorem~1.2]{CMS24} assumes unweighted square summability of the trace
differences on the whole boundary and uses their norm together with the
supremum of the eigenvalue gaps. For a fixed Lipschitz Robin coefficient,
\cite[Theorem~1.3]{CMS24} gives a logarithmic estimate for the potential
from the eigenvalue gaps and a weighted $H^1$ trace discrepancy on an open
boundary subset, under further assumptions that include agreement of the
potentials near the boundary and a small weighted trace discrepancy on the
whole boundary.
When the potentials agree near the boundary, \cite[Corollary~1.5]{CMS26}
gives uniqueness from coincident eigenvalue tails and Dirichlet trace tails
on an open boundary patch, with a fixed Robin coefficient and the geometric
and coefficient assumptions of its Theorem~1.3. In the fixed-time setting
recalled at the beginning of the introduction, measurements on sets
covering the boundary also determine $q\in L^{n/2}(\Omega)$, including
$q\in L^{3/2}(\Omega)$ when $n=3$ \cite[Theorem~1.2 and Section~4.6]{MM26}.

For smooth compact Riemannian manifolds, Kachalov and Kurylev established
joint recovery of the potential and the Robin coefficient of a single
Schr\"odinger realization, up to an isometry fixing the boundary, from its
eigenvalues and full-boundary Dirichlet traces with finitely many indexed
pairs omitted \cite[Theorem~2 and Corollary~1]{KK96}; for a smooth domain
and smooth coefficients, Corollary~\ref{cor:incomplete} is thus contained in
that result. See also \cite{KK98}.
Kurylev, Lassas and Weder \cite[Theorem~1.3]{KLW05}
recover the isometry type, the potential and the reference impedance
from the spectrum and its response to impedance perturbations on a
boundary patch, through the gauge class \cite[Theorem~7.3]{KK98} and its
Schr\"odinger representative \cite[Lemma~2.29]{KKL01}. For the Laplacian with mixed
Dirichlet--Robin conditions, Santacesaria and Yachimura
\cite[Theorem~2]{SY20} identify a positive continuous Robin coefficient
from the principal eigenvalue and the normal derivative of its
eigenfunction on the Dirichlet boundary.

The determination of a Robin coefficient from Cauchy data of solutions on
an accessible part of the boundary arises in corrosion detection.
Identifiability and Lipschitz type stability estimates were proved in
\cite{CJ99}, stability estimates were obtained in \cite{ADR03,Cho04}, and
Lipschitz stability for piecewise constant Robin coefficients in
\cite{Sin07}. Theorem~\ref{thm:robin-local} uses infinitely many spectral
data instead of boundary measurements of solutions, and in exchange allows Robin coefficients in $L^{n-1}(\Gamma)$ of either
sign, without a priori bound or finite-dimensional assumption. Under
unweighted square summability of the restricted trace differences, it
bounds their difference on the observed patch from above and from below
by $\delta_{1/2}^\pm/\pi$.

For the Dirichlet Laplacian with potentials in
$L^{\max(2,3n/5)}(\Omega)$ bounded from below, Kian and Soccorsi
\cite[Theorem~1]{KS25} proved that square summability of the
differences of the normal derivatives of the eigenfunctions on $\Gamma$
yields $\norm{q-\tq}_{H^{-1}(\Omega)}\leq C\delta^{1/(n+2)}$, with $C$
independent of this sum. Theorem~\ref{thm:stab} has the same structure:
square summability of the full-boundary trace differences is only a
qualitative assumption. For the Robin realization with Dirichlet traces,
the Robin coefficient must first be identified (Corollary~\ref{cor:robin}),
and the boundary data of the oscillating solutions are of order $\tau$
(see \eqref{eq:gh}), a loss compensated by averaging over frequencies
(Section~\ref{sec:average}). On the other hand, no lower bound on the potentials
is needed, $L^{3/2}(\Omega)$ is reached when $n=3$, the exponent is $2/n$
for $r\geq\max(2,n/2)$, and the underlying Fourier bound has the optimal
constant $\abs\Omega$. In \cite[Theorem~1.3]{CMS26},
finitely many omitted traces are handled by a van der Corput type
inequality \cite[Section~4]{CMS26}; the mean-square estimate in
Section~\ref{sec:average} handles both finitely omitted traces and
square-summable trace differences.

\subsection{Strategy of the proofs}\label{sec:strategy}

\noindent\textit{Bounds for and identification of the Robin coefficient.}
The first step estimates $\alpha-\tal$ on the observed patch $\Gamma_0$,
without knowing either potential. For a large parameter $t>0$ and a
boundary datum $g$ supported in $\Gamma_0$, let $P_tg$ solve
$(-\Delta+q+t^2)u=0$ in $\Omega$, $\partial_\nu u+\alpha u=g$ on $\Gamma$,
and let $M_tg$ be the restriction of its trace to $\Gamma_0$. The solution
concentrates in a boundary layer of width $t^{-1}$: if $g$ is the trace of
a smooth function $F$, then $P_tg$ is close to $t^{-1}e^{-td}F$, where $d$
is the distance to $\Gamma$. A Green formula then shows that
\[
t^2\ps{(M_t-\widetilde M_t)g}{g}_0\approx-\int_{\Gamma_0}(\alpha-\tal)\abs{g}^2\,\dd\sigma,
\]
and this approximation remains valid, uniformly, for oscillating data
$g_\xi=Ge^{i\xi\cdot x'}$ with frequencies $\abs\xi\leq c\sqrt t$, where $c$ is
small (Lemmas~\ref{lem:robin-layer} and~\ref{lem:robin-diagonal}). On the
other hand, the eigenfunction expansion of $M_t$ splits $t^2(M_t-\widetilde M_t)$
into an eigenvalue part $L_t$ and a trace part $S_t$
(Lemma~\ref{lem:robin-split}). A factorization gives
$\norm{S_t}_{\mathrm{HS}}=O(\sqrt t)$, and truncating the series of
trace differences improves this to $o(\sqrt t)$. Since about
$t^{(n-1)/2}$ lattice frequencies satisfy $\abs\xi\leq c\sqrt t$ and
$n\geq3$, a Bessel inequality yields tests $g_\xi$ for which
$\ps{S_tg_\xi}{g_\xi}_0\to0$, so that
$\ps{L_tg_\xi}{g_\xi}_0\to-\int_{\Gamma_0}(\alpha-\tal)\abs{g_\xi}^2\,\dd\sigma$
(Lemma~\ref{lem:robin-tests}). The pairing $\ps{L_tg}{g}_0$ is a weighted
sum of the normalized gaps $\lambda_k^{-1/2}(\lambda_k-\tla_k)$, with
weights given by the spectral measure of $g$ for the second operator.
Testing the same functions against all parameters $\sqrt\kappa\,t$, $\kappa>0$, identifies
the limit of these weights; it does not depend on the coefficients and
produces the factor $1/\pi$ (Lemma~\ref{lem:robin-measure}). Localizing
the amplitude $G$ then gives the pointwise bounds \eqref{eq:robin-stab}.

\smallskip
\noindent\textit{Recovery and stability of the potential.} Once
$\alpha=\tal$ is known, we follow Isozaki's approach \cite{Iso91}, with
exponential solutions $e_\tau$, $\es$ of the Helmholtz equation at the
complex energy $(\tau+ib_0)^2$ such that $e_\tau\es=e^{-i\xi\cdot x}$. An
integral identity (Lemma~\ref{lem:id}) expresses $\widehat{\rho^0}(\xi)$
as a vanishing volume term plus a boundary term expanded on the
eigenfunctions. After averaging over frequencies, finitely many eigenpairs
contribute nothing (Section~\ref{sec:average}), and the others are
controlled by the gaps and the tails of the trace differences. This gives
$\abs{\widehat{\rho^0}}\leq\abs{\Omega}\delta$
(Proposition~\ref{prop:asym-fourier}), which a splitting in frequency
converts into an $H^{-1}$ estimate (Section~\ref{sec:stabproof}).
Section~\ref{sec:prel} contains the coercivity and resolvent estimates, the
properties of the distance to the boundary, and the proof of
Proposition~\ref{prop:gap}.

\section{Preliminaries}\label{sec:prel}

Throughout this section, $q \in L^{n/2}(\Omega,\RR)$ and
$\alpha \in L^s(\Gamma,\RR)$ fulfilling \eqref{eq:alpha} are fixed. All the
statements below apply to $(\tq,\tal)$ as well.

\subsection{The coercivity estimate}\label{sec:coer}

For $t \in (0,\infty)$, we put
\[
\mathfrak{w}_q(t) := \norm{q \mathbf{1}_{\{ \abs{q} > t \}}}_{L^{n/2}(\Omega)},
\]
where $\mathbf{1}_E$ denotes the characteristic function of a set $E$. The
function $\mathfrak{w}_q$ is non-increasing, and $\mathfrak{w}_q(t) \to 0$ as
$t \to \infty$, by the dominated convergence theorem. Splitting $q$ on
$\{\abs q>t\}$ and $\{\abs q\leq t\}$ and applying H\"older's inequality to
the first part, we get
\begin{equation}\label{eq:absorb}
\int_\Omega \abs{q} \abs{u}^2\, \dd x
\leq C_S^2 \mathfrak{w}_q(t) \norm{u}_V^2 + t \norm{u}_H^2,
\quad u \in V,\ t \in (0,\infty).
\end{equation}
For the boundary term, put $\alpha_-:=\max\{-\alpha,0\}$. For $u\ne0$, the choice
$\varepsilon=(\norm u_H/(2\norm u_V))^2$ in \eqref{eq:gris} gives
$\norm{\gamma u}_{L^2(\Gamma)}^2\leq3C_\Gamma\norm u_H\norm u_V$. We show that
\begin{equation}\label{eq:alpha-minus}
\int_\Gamma\alpha_-\abs{\gamma u}^2\,\dd\sigma
\leq \tfrac14\norm{u}_V^2+C_\alpha\norm{u}_H^2,\qquad u\in V.
\end{equation}
If $s>n-1$, put $\vartheta:=(n-1)/s\in(0,1)$. Since
$1/(2s')=(1-\vartheta)/2+\vartheta(n-2)/(2(n-1))$, interpolation between this
$L^2$ trace bound and \eqref{eq:trace} yields
\[
\norm{\gamma u}_{L^{2s'}(\Gamma)}^2
\leq C_{\Omega,s}\norm{u}_V^{1+\vartheta}\norm{u}_H^{1-\vartheta},
\qquad u\in V.
\]
H\"older's inequality and Young's inequality with the exponents
$2/(1+\vartheta)$ and $2/(1-\vartheta)$ give \eqref{eq:alpha-minus} with
$C_\alpha=C_{n,\Omega,s}\norm{\alpha_-}_{L^s(\Gamma)}^{2/(1-\vartheta)}$.
If $s=n-1$, choose $m>0$ such that
$C_\Omega^2\norm{\alpha_-\mathbf{1}_{\{\alpha_->m\}}}_{L^{n-1}(\Gamma)}\leq1/8$,
which is possible by dominated convergence. By H\"older's
inequality, the critical trace estimate in \eqref{eq:trace}, and the
$L^2$ trace bound above,
\[
\int_\Gamma\alpha_-\abs{\gamma u}^2\,\dd\sigma
\leq \tfrac18\norm u_V^2+3C_\Gamma m\norm u_H\norm u_V
\leq \tfrac14\norm u_V^2+18C_\Gamma^2m^2\norm u_H^2 ,
\]
which is \eqref{eq:alpha-minus} with $C_\alpha=18C_\Gamma^2m^2$.

Define
\[
t_q := 1 + \inf \left\{ t \in (0,\infty);\
C_S^2 \mathfrak{w}_q(t) \leq \tfrac14 \right\},
\]
which is finite since $\mathfrak{w}_q(t) \to 0$ as $t \to \infty$. As
$\mathfrak{w}_q$ is non-increasing, we have
$C_S^2 \mathfrak{w}_q(t_q) \leq \tfrac14$. Using \eqref{eq:absorb} with
$t=t_q$, \eqref{eq:alpha-minus} and
$\norm{\nabla u}_{L^2(\Omega)^n}^2 = \norm{u}_V^2 - \norm{u}_H^2$, we obtain
\eqref{eq:coer} with
\[
\lambda^*:=\lambda_{q,\alpha}^*:=1+t_q+C_\alpha .
\]
The shift $\lambda^*\geq1$ depends on $n$, $\Omega$, $s$, and the function
$\mathfrak{w}_q$. Its dependence on $\alpha$ is through
$\norm{\alpha_-}_{L^s(\Gamma)}$ if $s>n-1$, and through the
$L^{n-1}(\Gamma)$ tail of $\alpha_-$ if $s=n-1$.

In the rest of this section, $\lambda^*$ is the constant of
\eqref{eq:coer}. For a fixed $b_0\in(0,1]$, we set
\[
\lambda_\tau := (\tau+i b_0)^2=\tau^2-b_0^2+2i b_0\tau,\qquad \tau\geq1,
\]
which lies in the resolvent set of $A$ since $\im\lambda_\tau=2b_0\tau>0$.

\subsection{The form norm and the variational resolvent}\label{sec:res}

Equip $V$ with the scalar product
$\fra_*(v,w) := \fra(v,w)+\lambda^*(v,w)$, and write
$\norm{v}_*^2=\fra_*(v,v)$. By \eqref{eq:coer} and the continuity of $\fra$,
\begin{equation}\label{eq:normequiv}
\tfrac12\norm v_V^2\leq\norm v_*^2\leq C\norm v_V^2,\qquad v\in V .
\end{equation}

\begin{lemma}\label{lem:formnorm}
The family $\{(\lambda_k+\lambda^*)^{-1/2}\phi_k,\ k\in\NN\}$ is an
orthonormal basis of $(V,\fra_*)$. Consequently, every $v\in V$ satisfies
$v=\sum_{k\geq1}(v,\phi_k)\phi_k$, with convergence in $V$, and
\begin{equation}\label{eq:formnorm}
\norm{v}_*^2=\sum_{k\geq 1}(\lambda_k+\lambda^*)\abs{(v,\phi_k)}^2, \qquad
\norm{F}_{*,\mathrm{dual}}^2
=\sum_{k\geq 1}\frac{\abs{\ps{F}{\phi_k}_{V^*,V}}^2}{\lambda_k+\lambda^*}
\leq 2\norm{F}_{V^*}^2,
\end{equation}
for all $v\in V$ and $F\in V^*$, where $\norm{\cdot}_{*,\mathrm{dual}}$ is the
dual norm of $\norm{\cdot}_*$. In particular,
$\fra(v,v)=\sum_{k\geq1}\lambda_k\abs{(v,\phi_k)}^2$ for $v\in V$.
Moreover, let $\lambda\in\CC\setminus\sigma(A)$. For every $F\in V^*$, the
equation $(\mathcal A-\lambda J)w=F$ has a unique solution $w\in V$, which
we denote by $R_\lambda F$. It is given by
\begin{equation}\label{eq:resolvent-series}
R_\lambda F=\sum_{k\geq1}
\frac{\ps{F}{\phi_k}_{V^*,V}}{\lambda_k-\lambda}\,\phi_k ,
\end{equation}
where the series converges in $V$, and
\begin{equation}\label{eq:resolvent-norm}
\norm{R_\lambda F}_V\leq2\mu_\lambda\norm F_{V^*},\qquad
\mu_\lambda:=\sup_{k\geq1}\frac{\lambda_k+\lambda^*}{\abs{\lambda_k-\lambda}}<\infty .
\end{equation}
Finally, $R_\lambda$ coincides on $H$ with $(A-\lambda)^{-1}$.
\end{lemma}

\begin{proof}
By \eqref{eq:eig}, $\fra_*(\phi_k,v)=(\lambda_k+\lambda^*)(\phi_k,v)$ for all
$v\in V$. Hence
the family is orthonormal in $(V,\fra_*)$, and it is complete, since
$\fra_*$-orthogonality to all the $\phi_k$ forces $(\phi_k,v)=0$ for all
$k$. Parseval's identity, applied to $v$ and to the Riesz representative of
$F$ in $(V,\fra_*)$, gives the expansion of $v$ and the two identities of
\eqref{eq:formnorm}, and the inequality follows from \eqref{eq:normequiv}.
Next, $\varrho_\lambda:=\operatorname{dist}(\lambda,\sigma(A))>0$ and
$(\lambda_k+\lambda^*)/\abs{\lambda_k-\lambda}
\leq1+\abs{\lambda+\lambda^*}/\varrho_\lambda$,
so that $\mu_\lambda<\infty$, and the coefficients
$c_k:=\ps{F}{\phi_k}_{V^*,V}/(\lambda_k-\lambda)$ satisfy
$\sum_k(\lambda_k+\lambda^*)\abs{c_k}^2\leq\mu_\lambda^2\norm F_{*,\mathrm{dual}}^2$. Thus
$w:=\sum_kc_k\phi_k$ converges in $V$ and satisfies \eqref{eq:resolvent-norm}.
Since $\ps{(\mathcal A-\lambda J)w}{\phi_j}_{V^*,V}=c_j(\lambda_j-\lambda)
=\ps{F}{\phi_j}_{V^*,V}$ for every $j$ and the finite linear combinations
of the $\phi_j$ are dense in $V$, $w$ solves the equation; uniqueness
follows in the same way, and $(A-\lambda)^{-1}f$ solves the same equation
for $f\in H$.
\end{proof}

For $\theta\in[0,1]$, let
\[
p_\theta:=\frac{2n}{n+2\theta}, \qquad p_\theta^*:=\frac{2n}{n-2\theta}.
\]
These exponents are conjugate, with $p_0=p_0^*=2$, $p_1=p$, $p_1^*=p^*$,
$1/p_\theta=(1-\theta)/2+\theta/p$ and $1/p_\theta^*=(1-\theta)/2+\theta/p^*$.
We identify $f\in L^{p_\theta}(\Omega)$ with the element
$v\mapsto\int_\Omega f\overline v\,\dd x$ of $V^*$, whose norm is at most
$C_S\norm f_{L^p(\Omega)}\leq C\norm f_{L^{p_\theta}(\Omega)}$, since
$p\leq p_\theta$ and $\Omega$ is bounded. Thus $w=R_\lambda f$ is the unique element of $V$
such that
\begin{equation}\label{eq:w}
\fra(w,v)-\lambda(w,v)=\int_\Omega f\overline v\,\dd x,\qquad v\in V.
\end{equation}

\begin{lemma}\label{lem:res}
There exists $C>0$, depending only on $n$, $\Omega$, $b_0$, and the
shift $\lambda^*$ of \eqref{eq:coer}, such that for all $\theta\in[0,1]$,
$f\in L^{p_\theta}(\Omega)$ and $\tau\geq1$, the function
$w:=R_{\lambda_\tau}f$ satisfies
\begin{align}
\norm{w}_{L^{p_\theta^*}(\Omega)}
& \leq C \tau^{-1+2\theta} \norm{f}_{L^{p_\theta}(\Omega)}, \label{eq:res1}\\
\norm{w}_H & \leq C \tau^{-1+\theta} \norm{f}_{L^{p_\theta}(\Omega)},
\label{eq:res2}\\
\norm{w}_V & \leq C \tau^{\theta} \norm{f}_{L^{p_\theta}(\Omega)}.
\label{eq:res3}
\end{align}
\end{lemma}

\begin{proof}
\textit{Step 1: the endpoint bounds.} Since
$\abs{\lambda_k-\lambda_\tau}\geq\im\lambda_\tau=2b_0\tau$ and
$\abs{\lambda_\tau+\lambda^*}\leq(4+\lambda^*)\tau^2$, we have
$\mu_{\lambda_\tau}\leq C\tau$, and \eqref{eq:resolvent-norm} gives
$\norm{R_{\lambda_\tau}}_{V^*\to V}\leq C\tau$. Combined with the Sobolev
embedding, this yields $\norm{R_{\lambda_\tau}}_{L^p\to L^{p^*}}\leq C\tau$. On
$H$, the spectral theorem gives
$\norm{(A-\lambda_\tau)^{-1}}_{H\to H}\leq(2b_0\tau)^{-1}$.

\textit{Step 2: interpolation.} The operator $R_{\lambda_\tau}$ is defined on
$L^p(\Omega)\supset L^2(\Omega)$. By the Riesz--Thorin interpolation theorem
and the relations between $p_\theta$, $p_\theta^*$, $p$ and $p^*$, its norm
from $L^{p_\theta}(\Omega)$ into $L^{p_\theta^*}(\Omega)$ is at most
$((2b_0\tau)^{-1})^{1-\theta}(C\tau)^{\theta}\leq C\tau^{-1+2\theta}$. This is
\eqref{eq:res1}.

\textit{Step 3: the bounds in $H$ and $V$.} Taking $v = w$ in \eqref{eq:w}
with $\lambda = \lambda_\tau$, we get
\[
\fra(w,w) - (\tau^2-b_0^2+2i b_0\tau) \norm{w}_H^2
= \int_\Omega f \overline{w}\, \dd x,
\qquad
\Abs{\int_\Omega f \overline{w}\, \dd x}
\leq C \tau^{-1+2\theta} \norm{f}_{L^{p_\theta}(\Omega)}^2,
\]
by H\"older's inequality and \eqref{eq:res1}, where $\fra(w,w)$ is real.
The imaginary part gives $2b_0\tau \norm{w}_H^2 \leq C \tau^{-1+2\theta}
\norm{f}_{L^{p_\theta}(\Omega)}^2$, which is \eqref{eq:res2}. The real
part, \eqref{eq:coer} and \eqref{eq:res2} give
$\tfrac12 \norm{w}_V^2 \leq (\tau^2 + \lambda^*) \norm{w}_H^2
+ C \tau^{-1+2\theta} \norm{f}_{L^{p_\theta}(\Omega)}^2
\leq C \tau^{2\theta} \norm{f}_{L^{p_\theta}(\Omega)}^2$,
which is \eqref{eq:res3}.
\end{proof}

\subsection{The Robin boundary value problem}\label{sec:bvp}

Let $\lambda\in\CC\setminus\sigma(A)$ and let $g \in L^2(\Gamma)$. Since
$v \mapsto \ps{g}{v_{|\Gamma}}_\Gamma$ is a continuous anti-linear form on $V$
by \eqref{eq:trace}, Lemma~\ref{lem:formnorm} provides a unique
function $u_\lambda(g)\in V$ such that
\begin{equation}\label{eq:bvp}
\fra(u_\lambda(g),v) - \lambda (u_\lambda(g),v) = \ps{g}{v_{|\Gamma}}_\Gamma,
\quad v \in V.
\end{equation}
This is the variational formulation of the boundary value problem
\[
(-\Delta + q - \lambda) u = 0 \ \text{ in } \Omega, \qquad
\partial_\nu u + \alpha u = g \ \text{ on } \Gamma,
\]
the boundary condition being understood in $H^{-1/2}(\Gamma)$ as in
Section~\ref{sec:robin}. We write $\tu_\lambda(g)$ instead of $u_\lambda(g)$
when $(\tq,\tal)$ is substituted for $(q,\alpha)$.

\begin{lemma}\label{lem:bvp}
Let $\lambda\in\CC\setminus\sigma(A)$, let $g \in L^2(\Gamma)$ and put
$u := u_\lambda(g)$. Then the following properties hold.
\begin{enumerate}
\item[\textup{(a)}] For all $k \in \NN$, we have
\begin{equation}\label{eq:coef}
(u,\phi_k) = \frac{\ps{g}{\psi_k}_\Gamma}{\lambda_k - \lambda}
\quad \text{and} \quad
\int_\Omega u \phi_k\, \dd x
= \frac{1}{\lambda_k - \lambda} \int_\Gamma g \psi_k\, \dd\sigma.
\end{equation}
\item[\textup{(b)}] We have
\begin{equation}\label{eq:series}
u_{|\Gamma} = \sum_{k \geq 1}
\frac{\ps{g}{\psi_k}_\Gamma}{\lambda_k - \lambda}\, \psi_k,
\end{equation}
where the series converges in $L^2(\Gamma)$.
\end{enumerate}
\end{lemma}

\begin{proof}
(a) Since $\fra$ is Hermitian and $\lambda_k$ is real, we have
$\fra(u,\phi_k) = \overline{\fra(\phi_k,u)} = \lambda_k (u,\phi_k)$ by
\eqref{eq:eig}. Thus, taking $v = \phi_k$ in \eqref{eq:bvp}, we get the
first identity of \eqref{eq:coef}. As $q$ and $\alpha$ are real-valued,
$\overline{\phi_k}$ satisfies \eqref{eq:eig} as well, and the same
computation with $v = \overline{\phi_k}$ gives the second identity.

(b) By Lemma~\ref{lem:formnorm}, $u=\sum_k(u,\phi_k)\phi_k$ in $V$. Applying
the trace operator, which is continuous by \eqref{eq:trace}, and using the
first identity of \eqref{eq:coef}, we get \eqref{eq:series}.
\end{proof}

\subsection{The distance to the boundary}\label{sec:dist}

Let $d(x):=\operatorname{dist}(x,\Gamma)$ for $x\in\overline\Omega$, and
$\Omega_\eta:=\{x\in\Omega:\ d(x)<\eta\}$ for $\eta>0$.

\begin{lemma}\label{lem:distance}
There exist $d_0\in(0,1]$ and $C>0$, depending only on $\Omega$, such that:
\begin{enumerate}
\item[\textup{(a)}] $d\in W^{2,\infty}(\Omega_{d_0})$, $\abs{\nabla d}=1$ in
$\Omega_{d_0}$, and $\nabla d$ extends continuously to $\Omega_{d_0}\cup\Gamma$
with $\nabla d=-\nu$ on $\Gamma$;
\item[\textup{(b)}] $\abs{\Omega_\eta}\leq C\eta$ for $0<\eta\leq d_0$;
\item[\textup{(c)}]
$\norm{e^{-td}\mathbf 1_{\Omega_{d_0}}}_{L^2(\Omega)}^2\leq Ct^{-1}$ for $t\geq1$.
\end{enumerate}
\end{lemma}

\begin{proof}
(a) Since $\Gamma$ is a compact $C^{1,1}$ hypersurface, $\Omega$ satisfies a
uniform ball condition, $\Gamma$ has positive reach $d_1>0$, and $\nu$ is
Lipschitz continuous on $\Gamma$ \cite[Theorems~2.5 and~2.6]{Dal18}. By
\cite[Definition~4.1 and Theorem~4.8(3), (5), (8)]{Fed59}, every
$x\in\overline\Omega$ with $d(x)<d_1$ has a unique nearest point
$\mathrm{pr}(x)\in\Gamma$, the map $\mathrm{pr}$ is Lipschitz continuous on
$\{d\leq d_1/2\}$, and $d$ is continuously differentiable in $\Omega_{d_1}$
with $\nabla d(x)=(x-\mathrm{pr}(x))/d(x)$. For $x\in\Omega_{d_1}$, the vector
$x-\mathrm{pr}(x)$ is normal to $\Gamma$ at $\mathrm{pr}(x)$, and the segment
$(\mathrm{pr}(x),x]$ does not meet $\Gamma$, hence lies in $\Omega$. Since
$\mathrm{pr}(x)+s\nu(\mathrm{pr}(x))\notin\overline\Omega$ for small $s>0$, $\nu$ being the
outward normal, we get $x-\mathrm{pr}(x)=-d(x)\nu(\mathrm{pr}(x))$, that is,
\begin{equation}\label{eq:graddist}
\nabla d(x)=-\nu(\mathrm{pr}(x)),\qquad x\in\Omega_{d_1}.
\end{equation}
With $d_0:=\min\{1,d_1/2\}$, \eqref{eq:graddist} shows that $\nabla d$ is
Lipschitz continuous on $\Omega_{d_0}$, extends by $-\nu$ to $\Gamma$, and has
modulus one. By Rademacher's theorem, $d\in W^{2,\infty}(\Omega_{d_0})$.

(b) Cover $\Gamma$ by finitely many cylinders $C_j=B_j'\times(-h_j,h_j)$ in
which, in suitable orthonormal coordinates, $\Omega\cap C_j$ is the part
above the graph of a function $\varphi_j$ with Lipschitz constant at most
$L$. By compactness, we may reduce $d_0$ so that each $y\in\Gamma$ satisfies
$\operatorname{dist}(y,\RR^n\setminus C_j)>d_0$ for some $j$. If
$0<\eta\leq d_0$, $x\in\Omega_\eta$ and $y\in\Gamma$ satisfies
$\abs{x-y}=d(x)$, such a $C_j$ contains both points, and in its coordinates
$0<x_n-\varphi_j(x')\leq\abs{x_n-\varphi_j(y')}+\abs{\varphi_j(y')-\varphi_j(x')}
\leq(1+L)\eta$. Fubini's theorem gives
$\abs{\Omega_\eta}\leq(1+L)\eta\sum_j\abs{B_j'}$.

(c) The sets $A_j:=\{x\in\Omega_{d_0}:\ j/t\leq d(x)<(j+1)/t\}$,
$j\geq0$, are contained in $\Omega_{\min\{d_0,(j+1)/t\}}$, so
$\abs{A_j}\leq C(j+1)/t$ by (b). Since $e^{-2td}\leq e^{-2j}$ on $A_j$,
summing over $j$ proves (c).
\end{proof}

We fix $\chi\in C^\infty([0,\infty))$ with $0\leq\chi\leq1$, $\chi=1$ on
$[0,d_0/3]$ and $\chi=0$ on $[2d_0/3,\infty)$.

\subsection{Proof of Proposition~\ref{prop:gap}}\label{sec:gap}

Let $q$, $\tq$, $\alpha$ and $\tal$ be as in Proposition~\ref{prop:gap}, and
put $\rho := q - \tq\in L^n(\Omega)$ and
$\beta := \alpha - \tal \in L^\infty(\Gamma)$. By the min-max principle (see,
e.g., \cite[Section~XIII.1]{RS78}), we have for all $k \in \NN$,
\begin{equation}\label{eq:minmax}
\tla_k = \min_{W} \max_{u \in W \setminus \{0\}}
\frac{\tfra(u,u)}{\norm{u}_H^2},
\end{equation}
where $W$ runs over the $k$-dimensional subspaces of $V$, and the same holds
true for $\lambda_k$ upon substituting $\fra$ for $\tfra$. Since
$\tq = q - \rho$ and $\tal = \alpha - \beta$, we have
\[
\tfra(u,u) = \fra(u,u) - \int_\Omega \rho \abs{u}^2\, \dd x
- \int_\Gamma \beta \abs{u}^2\, \dd\sigma, \quad u \in V.
\]

\smallskip
\noindent\textit{A trace inequality with leading constant $2$.} By
Lemma~\ref{lem:distance}(a), the vector field
$X:=-\chi(d)\nabla d$ belongs to $W^{1,\infty}(\Omega)^n$, and $\abs X\leq1$
in $\Omega$ and $X=\nu$ on $\Gamma$. For $v\in V$, the divergence theorem
applied to $\abs v^2X\in W^{1,1}(\Omega)^n$ gives
\[
\int_\Gamma\abs v^2\,\dd\sigma
=\int_\Omega\bigl(2\re(\overline v\nabla v)\cdot X+\abs v^2\operatorname{div}X\bigr)\dd x ,
\]
and hence, with $C_X:=\norm{\operatorname{div}X}_{L^\infty(\Omega)}$,
\begin{equation}\label{eq:trace-sharp}
\norm{v_{|\Gamma}}_{L^2(\Gamma)}^2\leq2\norm v_H\norm{\nabla v}_{L^2(\Omega)^n}
+C_X\norm v_H^2,\qquad v\in V .
\end{equation}

\smallskip
\noindent\textit{The two perturbation terms.} For $T>0$, put
$h_T:=\rho\mathbf 1_{\{\abs\rho>T\}}$, so that
$\norm{h_T}_{L^n(\Omega)}\to0$ as $T\to\infty$. Since
$1/n+1/p^*+1/2=1$, H\"older's inequality and the Sobolev embedding give
\[
\Abs{\int_\Omega\rho\abs u^2\,\dd x}
\leq T\norm u_H^2+C_S\norm{h_T}_{L^n(\Omega)}\norm u_V\norm u_H,
\qquad u\in V.
\]
Let $\varepsilon\in(0,1/2)$. Applying
\eqref{eq:absorb} with $t$ such that $C_S^2\mathfrak w_q(t)\leq\varepsilon/2$,
and the proof of \eqref{eq:alpha-minus} with $\varepsilon/2$ in place of
$1/4$, we get a constant $C_\varepsilon$ such that
\[
\int_\Omega\abs q\abs u^2\,\dd x+\int_\Gamma\alpha_-\abs u^2\,\dd\sigma
\leq\varepsilon\norm u_V^2+C_\varepsilon\norm u_H^2,\qquad u\in V .
\]

\smallskip
\noindent\textit{Conclusion.} Let $k$ be such that $\lambda_k>0$, let
$V_k$ be the subspace of $V$ spanned by $\phi_1,\ldots,\phi_k$, and let
$u=\sum_{j\leq k}c_j\phi_j\in V_k$. Then
$\fra(u,u)=\sum_{j\leq k}\lambda_j\abs{c_j}^2\leq\lambda_k\norm u_H^2$, so
that $\norm u_V^2\leq2(\lambda_k+\lambda^*)\norm u_H^2$ by \eqref{eq:coer}.
Since moreover
$\fra(u,u)\geq\norm{\nabla u}_{L^2(\Omega)^n}^2-\int_\Omega\abs q\abs u^2\,\dd x
-\int_\Gamma\alpha_-\abs u^2\,\dd\sigma$, we get
$(1-\varepsilon)\norm{\nabla u}_{L^2(\Omega)^n}^2
\leq(\lambda_k+1+C_\varepsilon)\norm u_H^2$. Bounding
$\abs{\int_\Gamma\beta\abs u^2\,\dd\sigma}$ by \eqref{eq:trace-sharp}, we
infer from \eqref{eq:minmax} with $W=V_k$ that
$\tla_k-\lambda_k\leq F_\varepsilon(\lambda_k)$, where, for $x>0$,
\[
F_\varepsilon(x):=T+\sqrt2\,C_S\norm{h_T}_{L^n(\Omega)}(x+\lambda^*)^{1/2}
+\norm\beta_{L^\infty(\Gamma)}\Bigl(\frac{2(x+1+C_\varepsilon)^{1/2}}
{(1-\varepsilon)^{1/2}}+C_X\Bigr).
\]
Exchanging the roles of $(q,\alpha)$ and $(\tq,\tal)$ gives
$\lambda_k-\tla_k\leq\widetilde F_\varepsilon(\tla_k)$ when $\tla_k>0$,
where $\widetilde F_\varepsilon$ is defined in the same way with a
constant $\widetilde C_\varepsilon$. Both functions are nondecreasing. Hence,
if $\tla_k\geq\lambda_k$, then
$\abs{\lambda_k-\tla_k}\leq F_\varepsilon(\lambda_k)$, and if
$0<\tla_k<\lambda_k$, then
$\abs{\lambda_k-\tla_k}\leq\widetilde F_\varepsilon(\tla_k)
\leq\widetilde F_\varepsilon(\lambda_k)$. Dividing by
$\lambda_k^{1/2}$ and letting $k\to\infty$, we obtain
$\delta_{1/2}\leq\sqrt2\,C_S\norm{h_T}_{L^n(\Omega)}
+2(1-\varepsilon)^{-1/2}\norm\beta_{L^\infty(\Gamma)}$, and
\eqref{eq:gap-sharp} follows as $T\to\infty$ and $\varepsilon\downarrow0$.

\section{Identification of the Robin coefficient}\label{sec:robinproof}

In this section we prove Theorem~\ref{thm:robin-local} for an arbitrary
nonempty relatively open subset $\Gamma_0$ of $\Gamma$.
Corollary~\ref{cor:robin} then follows by taking $\Gamma_0=\Gamma$ and
using Proposition~\ref{prop:gap}. We follow the strategy described in
Section~\ref{sec:strategy}.

\subsection{Notation and standing assumptions}

Set $H_\Gamma=L^2(\Gamma)$ and $H_0=L^2(\Gamma_0)$, with inner product
$\ps{\cdot}{\cdot}_0$. Let $\gamma:V\to H_\Gamma$ be the trace operator and
$E:H_0\to H_\Gamma$ the extension by zero. Then $E$ is an isometry, its
adjoint $E^*$ is the restriction to $\Gamma_0$, and we put
$\gamma_0:=E^*\gamma$. For $k\in\NN$ we write
\[
\rho=q-\tq,\qquad \beta=\alpha-\tal,\qquad
\psi_{k,0}=E^*\psi_k,\qquad \tpsi_{k,0}=E^*\tpsi_k,\qquad
\Theta_{k,0}=\psi_{k,0}-\tpsi_{k,0},
\]
and we assume \eqref{eq:robin-hyp}, that is,
\begin{equation}\label{eq:robin-hyp0}
\sum_{k\geq1}\norm{\Theta_{k,0}}_{H_0}^2<\infty
\quad\text{and}\quad
\lambda_k-\tla_k=O(\lambda_k^{1/2})\ \text{ as }k\to\infty .
\end{equation}
In this section the constants may depend on $n$, $\Omega$, $\Gamma_0$, the two coefficient
pairs and, once they are fixed below, on the admissible cylinder $U$, the
amplitude $G$ and its derivatives, and the cube $Q_0$; they do not depend
on the parameters $t$, $\xi$, $c$, $N$ and $j$ introduced below, unless
this is indicated by a subscript.

\subsection{The boundary operators at negative spectral parameter}

Let $\lambda^*$ be the common coercivity shift fixed in
Section~\ref{sec:results}, and put $t_0:=\max\{2,(2\lambda^*)^{1/2}\}$. For
$t\geq t_0$, $-t^2<-\lambda^*$ lies in the resolvent sets of $A$ and $\tA$,
and we put
\[
P_tg:=u_{-t^2}(Eg),\qquad M_tg:=\gamma_0P_tg ,\qquad g\in H_0,
\]
and define $\widetilde P_t$ and $\widetilde M_t$ in the same way with
$(\tq,\tal)$. Thus $P_tg$ solves $(-\Delta+q+t^2)u=0$ in $\Omega$,
$\partial_\nu u+\alpha u=Eg$ on $\Gamma$, and $M_t$ is the compression to
$H_0$ of the Robin-to-Dirichlet operator at the spectral parameter $-t^2$.
With $\fra_t(u,v):=\fra(u,v)+t^2(u,v)$, the definition \eqref{eq:bvp} reads
\begin{equation}\label{eq:robin-var}
\fra_t(P_tg,v)=\ps{g}{\gamma_0v}_0,\qquad v\in V .
\end{equation}

\smallskip
\noindent\textit{Energy estimates.} Let
$\norm{v}_{1,t}^2:=\norm{\nabla v}_{L^2(\Omega)^n}^2+t^2\norm{v}_H^2$, so that
$\norm v_H\leq t^{-1}\norm v_{1,t}$ and $\norm v_V\leq\norm v_{1,t}$. Since
$t^2-\lambda^*\geq t^2/2$, \eqref{eq:coer} gives the first estimate below,
and \eqref{eq:gris} with $\varepsilon=t^{-2}$ gives the second one:
\begin{equation}\label{eq:robin-coer}
\fra_t(v,v)\geq\tfrac12\norm v_{1,t}^2,\qquad
\norm{\gamma v}_{H_\Gamma}^2\leq C_\Gamma t^{-1}\norm v_{1,t}^2,\qquad v\in V .
\end{equation}
Both estimates also hold for the tilded form. Taking $v=P_tg$ in
\eqref{eq:robin-var}, we deduce that
\begin{equation}\label{eq:robin-poissonnegative}
\norm{P_tg}_{1,t}\leq 2C_\Gamma^{1/2}t^{-1/2}\norm{g}_{H_0},\qquad
\norm{P_tg}_{H}\leq 2C_\Gamma^{1/2}t^{-3/2}\norm{g}_{H_0},\qquad g\in H_0 ,
\end{equation}
and the same bounds hold for $\widetilde P_t$. By \eqref{eq:robin-var} and
the Hermitian symmetry of $\fra_t$, we have
$\ps{g}{M_th}_0=\fra_t(P_tg,P_th)=\ps{M_tg}{h}_0$ for $g,h\in H_0$. Thus
$M_t$ is self-adjoint and nonnegative on $H_0$, and
\begin{equation}\label{eq:robin-Mpos}
\ps{M_tg}{g}_0=\fra_t(P_tg,P_tg)\leq\norm g_{H_0}\norm{\gamma P_tg}_{H_\Gamma}
\leq2C_\Gamma t^{-1}\norm g_{H_0}^2 .
\end{equation}

\smallskip
\noindent\textit{Spectral representation.} By Lemma~\ref{lem:bvp}(a), the
$H$-Fourier coefficients of $P_tg$ are
$(P_tg,\phi_k)=\ps{g}{\psi_{k,0}}_0/(\lambda_k+t^2)$. Since
$\fra_t(v,v)=\sum_k(\lambda_k+t^2)\abs{(v,\phi_k)}^2$ by
Lemma~\ref{lem:formnorm}, \eqref{eq:robin-Mpos} gives
\begin{equation}\label{eq:robin-quadratic}
\sum_{k\geq1}\frac{\abs{\ps{g}{\psi_{k,0}}_0}^2}{\lambda_k+t^2}
=\ps{M_tg}{g}_0\leq 2C_\Gamma t^{-1}\norm{g}_{H_0}^2,\qquad g\in H_0 .
\end{equation}
The same statements hold for $\widetilde P_t$ and $\widetilde M_t$, with
$\tla_k$ and $\tpsi_{k,0}$.

\smallskip
\noindent\textit{The splitting.} For $f,h\in H_0$, let
$f\otimes h$ be the operator $g\mapsto\ps{g}{h}_0\,f$; its
operator and Hilbert--Schmidt norms are equal to
$\norm f_{H_0}\norm h_{H_0}$. We split $t^2(M_t-\widetilde M_t)$
into a trace part $S_t$ and an eigenvalue part $L_t$:
\begin{equation}\label{eq:robin-tracepart}
S_t
:=\sum_{k\geq1}\frac{t^2}{\lambda_k+t^2}
   \bigl(\psi_{k,0}\otimes\psi_{k,0}-\tpsi_{k,0}\otimes\tpsi_{k,0}\bigr),
\qquad
L_t:=t^2(M_t-\widetilde M_t)-S_t ,
\end{equation}
where the series converges by Lemma~\ref{lem:robin-split} below, and we
denote by $S_t^{(N)}$ its partial sum over $k\leq N$.

For $t\geq t_0$ we put
\[
\omega(t):=\sup_{k\geq1}\frac{\abs{\lambda_k-\tla_k}}{\lambda_k+t^2},
\qquad
\varpi_{t,k}:=\frac{\tla_k+t^2}{\lambda_k+t^2}.
\]
Since $\lambda_k,\tla_k>-\lambda^*\geq-t^2/2$, both $\lambda_k+t^2$ and
$\tla_k+t^2$ are at least $t^2/2$.

\begin{lemma}\label{lem:robin-split}
For $t\geq t_0$, the number $\omega(t)$ is finite, and $\omega(t)=O(t^{-1})$
as $t\to\infty$. The series \eqref{eq:robin-tracepart} converges in
Hilbert--Schmidt norm, and
\begin{equation}\label{eq:robin-splitbounds}
\norm{S_t}_{\mathrm{HS}}=o(\sqrt t)\quad\text{as } t\to\infty .
\end{equation}
Finally, for $g\in H_0$ and $t\geq t_0$, with an absolutely convergent series,
\begin{equation}\label{eq:robin-ldiag}
\ps{L_tg}{g}_0=\sum_{k\geq1}\ell_{t,k}\abs{\ps{g}{\tpsi_{k,0}}_0}^2,
\qquad
\ell_{t,k}:=\frac{t^2(\tla_k-\lambda_k)}{(\lambda_k+t^2)(\tla_k+t^2)} .
\end{equation}
\end{lemma}

\begin{proof}
\textit{Step 1: the eigenvalue gaps.} Since $\delta_{1/2}<\infty$ and
$\lambda_k\to+\infty$, there is $k_1\in\NN$ such that $\lambda_k>0$ and
$\abs{\lambda_k-\tla_k}\leq(\delta_{1/2}+1)\lambda_k^{1/2}$ for
$k>k_1$. Since $2t\lambda_k^{1/2}\leq\lambda_k+t^2$, these indices
contribute at most $(\delta_{1/2}+1)/(2t)$ to $\omega(t)$, and the finitely many indices
$k\leq k_1$ contribute at most
$2t^{-2}\max_{j\leq k_1}\abs{\lambda_j-\tla_j}$. Thus $\omega(t)$ is finite
and $\omega(t)=O(t^{-1})$. Moreover, $\abs{\varpi_{t,k}-1}\leq\omega(t)$ for all
$k$ and $t\geq t_0$.

\textit{Step 2: the trace part.} Define $D,B_t,\widehat B_t:H_0\to\ell^2(\NN)$
by
\[
Dg=\bigl(\ps{g}{\Theta_{k,0}}_0\bigr)_{k},\qquad
B_tg=\Bigl(\frac{t^2\ps{g}{\psi_{k,0}}_0}{\lambda_k+t^2}\Bigr)_{k},
\qquad
\widehat B_tg=\Bigl(\frac{t^2\ps{g}{\tpsi_{k,0}}_0}{\lambda_k+t^2}\Bigr)_{k}.
\]
By Parseval's identity and \eqref{eq:robin-poissonnegative},
$\norm{B_tg}_{\ell^2}=t^2\norm{P_tg}_H\leq2C_\Gamma^{1/2}t^{1/2}\norm g_{H_0}$. As the
$k$-th entry of $\widehat B_tg$ is $\varpi_{t,k}t^2(\widetilde P_tg,\tphi_k)$, we
also get $\norm{\widehat B_t}\leq2C_\Gamma^{1/2}(1+\omega(t))t^{1/2}$ for every
$t\geq t_0$. In particular, $\norm{\widehat B_t}\leq4C_\Gamma^{1/2}t^{1/2}$ for
large $t$. The operator
$D$ is Hilbert--Schmidt, with
$\norm D_{\mathrm{HS}}^2=\sum_k\norm{\Theta_{k,0}}_{H_0}^2$. Let $\Pi_N$ be
the orthogonal projection of $\ell^2(\NN)$ onto the coordinates $k\leq N$.
The identity
\[
\psi_{k,0}\otimes\psi_{k,0}-\tpsi_{k,0}\otimes\tpsi_{k,0}
=\psi_{k,0}\otimes\Theta_{k,0}+\Theta_{k,0}\otimes\tpsi_{k,0}
\]
shows that $S_t^{(N)}=B_t^*\Pi_ND+D^*\Pi_N\widehat B_t$. Hence, for $N<N'$,
\[
\norm{S_t^{(N')}-S_t^{(N)}}_{\mathrm{HS}}
\leq\bigl(\norm{B_t}+\norm{\widehat B_t}\bigr)
\Bigl(\sum_{k>N}\norm{\Theta_{k,0}}_{H_0}^2\Bigr)^{1/2},
\]
so that \eqref{eq:robin-tracepart} converges in Hilbert--Schmidt norm to
$S_t=B_t^*D+D^*\widehat B_t$.

\textit{Step 3: the Hilbert--Schmidt norm of $S_t$.} Fix $N$. Since
$t^2/(\lambda_k+t^2)\leq2$, the norm $\norm{S_t^{(N)}}_{\mathrm{HS}}$ is
bounded by a constant $C_N$ independent of $t$, and the estimate of Step~2
with $N'=\infty$ gives $t^{-1/2}\norm{S_t}_{\mathrm{HS}}\leq C_Nt^{-1/2}
+6C_\Gamma^{1/2}(\sum_{k>N}\norm{\Theta_{k,0}}_{H_0}^2)^{1/2}$. Letting
$t\to\infty$ and then $N\to\infty$, we get \eqref{eq:robin-splitbounds}.

\textit{Step 4: the eigenvalue part.} Let $g\in H_0$. By
\eqref{eq:robin-quadratic} for both problems, and by Step~2, the numbers
$t^2\ps{(M_t-\widetilde M_t)g}{g}_0$ and $\ps{S_tg}{g}_0$ are the sums of
the convergent series obtained by taking the quadratic forms termwise in
\eqref{eq:robin-quadratic} and \eqref{eq:robin-tracepart}. Subtracting
termwise, we get
\[
\ps{L_tg}{g}_0=\sum_{k\geq1}\Bigl(\frac{t^2}{\lambda_k+t^2}
-\frac{t^2}{\tla_k+t^2}\Bigr)\abs{\ps{g}{\tpsi_{k,0}}_0}^2 ,
\]
which is \eqref{eq:robin-ldiag}. Since
$\abs{\ell_{t,k}}\leq t^2\omega(t)(\tla_k+t^2)^{-1}$, this series
converges absolutely by \eqref{eq:robin-quadratic} for the tilded problem.
\end{proof}

\subsection{Localized oscillatory boundary data}

We first reduce \eqref{eq:robin-stab} to an estimate for localized
amplitudes, and then introduce the oscillatory boundary data.

\smallskip
\noindent\textit{Admissible cylinders.} We call a cylinder
$U=B'\times(-h,h)$, where $B'\subset\RR^{n-1}$ is an open ball, $h>0$, and
the coordinates $x=(x',x_n)$ are orthonormal coordinates attached to $U$,
admissible if $\Gamma\cap U=\{(x',\varphi(x')):x'\in B'\}$ for some
$\varphi\in C^{1,1}(\overline{B'})$ with $\abs\varphi<h/2$, and
$\Gamma\cap U\subset\Gamma_0$. Since $\Gamma$ is a compact $C^{1,1}$
hypersurface and $\Gamma_0$ is relatively open, every point of $\Gamma_0$
lies in an admissible cylinder, and by the Lindel\"of property, countably
many admissible cylinders cover $\Gamma_0$.

\begin{lemma}\label{lem:robin-amplitude}
Let $a_-\leq a_+$ be real numbers, and assume that
\[
a_-\int_{\Gamma_0}G^2\,\dd\sigma\leq\int_{\Gamma_0}\beta\,G^2\,\dd\sigma
\leq a_+\int_{\Gamma_0}G^2\,\dd\sigma
\]
for every admissible cylinder $U$ and every real valued
$G\in C_c^\infty(U)$. Then $a_-\leq\beta\leq a_+$ almost everywhere on
$\Gamma_0$.
\end{lemma}

\begin{proof}
Let $U$ be an admissible cylinder as above. For $x'\in B'$, put
$b(x'):=\beta(x',\varphi(x'))$ and
$w(x'):=(1+\abs{\nabla\varphi(x')}^2)^{1/2}$. Then $w$ is continuous and
$w\geq1$, and $bw\in L^1(B')$, since
$\int_{B'}\abs bw\,\dd x'=\int_{\Gamma\cap U}\abs\beta\,\dd\sigma$. Fix
$\zeta\in C_c^\infty((-h,h))$ with $\zeta=1$ on $[-h/2,h/2]$. For a real
valued $\vartheta\in C_c^\infty(B')$, the function
$G(x):=\vartheta(x')\zeta(x_n)$ belongs to $C_c^\infty(U)$, and
$G^2=\vartheta(x')^2$ on $\Gamma\cap U\subset\Gamma_0$, so that the
assumption gives $a_-\int\vartheta^2w\,\dd x'\leq\int b\,\vartheta^2w\,\dd x'
\leq a_+\int\vartheta^2w\,\dd x'$. Letting $\vartheta^2$ increase to the
indicator function of a ball $B'_r(y')$ with closure in $B'$, and then
$r\to0$, the Lebesgue differentiation theorem applied to $bw$ and $w$ gives
$a_-\leq b\leq a_+$ almost everywhere in $B'$, that is,
$a_-\leq\beta\leq a_+$ almost everywhere on $\Gamma\cap U$. Covering
$\Gamma_0$ by countably many admissible cylinders completes the proof.
\end{proof}

\smallskip
\noindent\textit{Choice of an amplitude.} From now on we fix an
admissible cylinder $U=B'\times(-h,h)$, with $\varphi$ as above, and a
real valued $G\in C_c^\infty(U)$, and we put
\begin{equation}\label{eq:robin-I}
I:=\int_{\Gamma_0} \beta\,G^2\,\dd\sigma,\qquad
I_0:=\int_{\Gamma_0}G^2\,\dd\sigma .
\end{equation}
By Lemma~\ref{lem:robin-amplitude} with $a_\pm=\delta_{1/2}^\pm/\pi$, the
estimate \eqref{eq:robin-stab} follows once we prove that
\begin{equation}\label{eq:robin-goal}
\frac{\delta_{1/2}^-}{\pi}I_0\leq I\leq\frac{\delta_{1/2}^+}{\pi}I_0 .
\end{equation}

\smallskip
\noindent\textit{Test functions.} With $d_0$ and $\chi$ as in
Section~\ref{sec:dist}, for $\xi\in\RR^{n-1}$ and $t\geq t_0$, we put
\[
F_\xi(x):=G(x)e^{i\xi\cdot x'},\qquad g_\xi:=\gamma_0F_\xi,\qquad
w_{t,\xi}:=t^{-1}e^{-td}\chi(d)F_\xi ,
\]
where $x'$ denotes the first $n-1$ coordinates attached to $U$, and
$w_{t,\xi}$ vanishes outside $\Omega_{d_0}$. Since the support of $G$ meets
$\Gamma$ only in $\Gamma_0$, we have $\gamma F_\xi=Eg_\xi$, and
\begin{equation}\label{eq:robin-gbound}
\abs{g_\xi}\leq\norm G_\infty,\qquad
\norm{g_\xi}_{H_0}^2=I_0\leq C_G^2,\quad
C_G:=\norm G_\infty\,\sigma(\Gamma)^{1/2},
\qquad \xi\in\RR^{n-1}.
\end{equation}
Finally, we put $e_{t,\xi}:=P_tg_\xi-w_{t,\xi}$ and
$\widetilde e_{t,\xi}:=\widetilde P_tg_\xi-w_{t,\xi}$.

\begin{lemma}\label{lem:robin-layer}
There exists $C>0$ such that, for every $c\in(0,1]$,
\begin{equation}\label{eq:robin-layererror}
\norm{t e_{t,\xi}}_V+\norm{t\widetilde e_{t,\xi}}_V\leq Cc+o(1),
\qquad |\xi|\leq c\sqrt t,
\end{equation}
where the remainder tends to zero as $t\to\infty$, uniformly in $\xi$
with $|\xi|\leq c\sqrt t$. Moreover,
$\norm{t w_{t,\xi}}_{L^{p^*}(\Omega)}\to0$ as $t\to\infty$, uniformly in
$\xi\in\RR^{n-1}$.
\end{lemma}

\begin{proof}
\textit{Step 1: the equation in $\Omega$.} Put $a_\xi:=\chi(d)F_\xi$. By
Lemma~\ref{lem:distance}(a), $a_\xi$ and $w_{t,\xi}=t^{-1}e^{-td}a_\xi$ belong
to $W^{2,\infty}(\Omega)$, and $\abs{a_\xi}\leq\norm G_\infty$,
$\abs{\nabla a_\xi}\leq C(1+\abs\xi)$, $\abs{\Delta a_\xi}\leq C(1+\abs\xi^2)$
almost everywhere. Since $\abs{\nabla d}=1$ on the support of $a_\xi$, a
direct computation gives
\[
(-\Delta+t^2)w_{t,\xi}
 =e^{-td}\bigl(2\nabla d\cdot\nabla a_\xi
                +a_\xi\Delta d-t^{-1}\Delta a_\xi\bigr),
\]
and Lemma~\ref{lem:distance}(c) yields
\begin{equation}\label{eq:robin-layerfree}
\norm{(-\Delta+t^2)w_{t,\xi}}_H
\leq Ct^{-1/2}\bigl(1+|\xi|+t^{-1}(1+|\xi|^2)\bigr).
\end{equation}

\textit{Step 2: the boundary values.} On $\Gamma$, we have $d=0$,
$\chi(d)=1$, $\chi'(d)=0$ and $\partial_\nu d=-1$. Hence
$\gamma w_{t,\xi}=t^{-1}Eg_\xi$ and $\partial_\nu w_{t,\xi}=Eg_\xi+t^{-1}\partial_\nu F_\xi$,
so that the residual in the Robin condition is
\[
b_{t,\xi}:=\partial_\nu w_{t,\xi}+\alpha\gamma w_{t,\xi}-Eg_\xi
=t^{-1}\bigl(\partial_\nu F_\xi+\alpha Eg_\xi\bigr),
\qquad
\norm{b_{t,\xi}}_{H_\Gamma}\leq Ct^{-1}(1+|\xi|),
\]
where we used $\alpha\in L^2(\Gamma)$, since $s\geq n-1\geq2$.

\textit{Step 3: the potential term.} Since $q\in L^p(\Omega)$ and
$\abs{qw_{t,\xi}}=t^{-1}\abs q\,e^{-td}\chi(d)\abs G$ does not depend on $\xi$,
dominated convergence gives
\begin{equation}\label{eq:robin-layerpot}
\sup_{\xi\in\RR^{n-1}}t\norm{qw_{t,\xi}}_{L^p(\Omega)}
=\norm{qe^{-td}\chi(d)G}_{L^p(\Omega)}\longrightarrow0
\qquad\text{as }t\to\infty .
\end{equation}

\textit{Step 4: the error equation.} Since $w_{t,\xi}\in H^2(\Omega)$, Green's
formula and \eqref{eq:robin-var} give, for $v\in V$,
\[
\fra_t(e_{t,\xi},v)=-\int_\Omega(-\Delta+t^2)w_{t,\xi}\,\overline v\,\dd x
-\int_\Omega qw_{t,\xi}\overline v\,\dd x
-\int_\Gamma b_{t,\xi}\overline{\gamma v}\,\dd\sigma .
\]
Taking $v=e_{t,\xi}$ and using \eqref{eq:robin-coer}, \eqref{eq:robin-layerfree}, H\"older's inequality
and the Sobolev embedding, we obtain
\begin{equation}\label{eq:robin-layer-bound}
\begin{split}
\norm{t e_{t,\xi}}_V\leq\norm{te_{t,\xi}}_{1,t}
&\leq C t^{-1/2}\bigl(1+|\xi|+t^{-1}(1+|\xi|^2)\bigr)\\
&\quad+C\norm{q e^{-td}\chi(d)G}_{L^p(\Omega)}.
\end{split}
\end{equation}
The same bound holds for $\norm{t\widetilde e_{t,\xi}}_V$, with $\tq$ in place
of $q$.

\textit{Step 5: conclusion.} If $c\in(0,1]$ and $|\xi|\leq c\sqrt t$, the
first term in \eqref{eq:robin-layer-bound} is at most $C(c+3t^{-1/2})$, and
the second one tends to zero, uniformly in $\xi$, by
\eqref{eq:robin-layerpot}. This proves \eqref{eq:robin-layererror}. Finally,
$\norm{t w_{t,\xi}}_{L^{p^*}(\Omega)}=\norm{e^{-td}\chi(d)G}_{L^{p^*}(\Omega)}$
tends to zero by dominated convergence.
\end{proof}

\subsection{The diagonal pairings}

\begin{lemma}\label{lem:robin-diagonal}
There exists $C>0$ such that, for every $c\in(0,1]$,
\begin{equation}\label{eq:robin-diagonal}
\ps{t^2(M_t-\widetilde M_t)g_\xi}{g_\xi}_0=-I+R_{t,\xi},
\qquad
\abs{R_{t,\xi}}\leq C(c+c^2)+o(1),
\qquad |\xi|\leq c\sqrt t,
\end{equation}
and
\begin{equation}\label{eq:robin-Mdiag}
t\ps{\widetilde M_tg_\xi}{g_\xi}_0=I_0+\widetilde R_{t,\xi},
\qquad
\abs{\widetilde R_{t,\xi}}\leq Cc+o(1),
\qquad |\xi|\leq c\sqrt t,
\end{equation}
where the remainders $o(1)$ tend to zero as $t\to\infty$, uniformly in
$\xi$ with $|\xi|\leq c\sqrt t$.
\end{lemma}

\begin{proof}
\textit{Step 1: an integral identity.} Let $g,h\in H_0$. By
\eqref{eq:robin-var} for the tilded problem with test function $P_tg$, and
by Hermitian symmetry, $\tfra_t(P_tg,\widetilde P_th)=\ps{M_tg}{h}_0$.
By \eqref{eq:robin-var} with test function $\widetilde P_th$ and the
self-adjointness of $\widetilde M_t$, $\fra_t(P_tg,\widetilde P_th)
=\ps{\widetilde M_tg}{h}_0$. Subtracting, we get
\begin{equation}\label{eq:robin-negative-green}
\ps{(M_t-\widetilde M_t)g}{h}_0
=-\int_\Omega \rho\,(P_tg)\overline{\widetilde P_th}\,\dd x
 -\int_\Gamma \beta\,(\gamma P_tg)
             \overline{\gamma\widetilde P_th}\,\dd\sigma ,
\end{equation}
where the boundary integral is over all of $\Gamma$, since the traces of the
solutions need not vanish outside $\Gamma_0$.

\textit{Step 2: the volume term.} We take $g=h=g_\xi$ and multiply
\eqref{eq:robin-negative-green} by $t^2$. By Lemma~\ref{lem:robin-layer} and
the Sobolev embedding,
$\norm{tP_tg_\xi}_{L^{p^*}(\Omega)}\leq\norm{tw_{t,\xi}}_{L^{p^*}(\Omega)}
+C_S\norm{te_{t,\xi}}_V\leq Cc+o(1)$, and similarly for
$t\widetilde P_tg_\xi$. Since $2/n+2/p^*=1$, H\"older's inequality bounds
the volume term by
$\norm\rho_{L^{n/2}(\Omega)}(Cc+o(1))^2\leq Cc^2+o(1)$.

\textit{Step 3: the boundary term.} Since $\gamma(tw_{t,\xi})=Eg_\xi$, we have
$\gamma(tP_tg_\xi)=Eg_\xi+\gamma(te_{t,\xi})$, and similarly for the tilded
problem. Expanding the boundary term, the contribution of the two factors
$Eg_\xi$ is $\int_{\Gamma_0}\beta G^2\,\dd\sigma=I$. By \eqref{eq:trace} and
Lemma~\ref{lem:robin-layer}, each of the two mixed terms is bounded by
$\norm\beta_{H_\Gamma}\norm G_\infty C_\Omega(Cc+o(1))$. By
\eqref{eq:bdry-cont}, the term with the two error factors is bounded by
$C(Cc+o(1))^2$. Collecting these bounds proves \eqref{eq:robin-diagonal}.

\textit{Step 4: the pairing with $\widetilde M_t$.} Since
$\widetilde M_tg_\xi=\gamma_0\widetilde P_tg_\xi$ and
$\gamma_0(tw_{t,\xi})=g_\xi$, we have
$t\widetilde M_tg_\xi=g_\xi+\gamma_0(t\widetilde e_{t,\xi})$. Hence, by
\eqref{eq:robin-gbound},
$t\ps{\widetilde M_tg_\xi}{g_\xi}_0=I_0
+\ps{\gamma_0(t\widetilde e_{t,\xi})}{g_\xi}_0$, and the last term is bounded
by $C_\Omega C_G\norm{t\widetilde e_{t,\xi}}_V\leq C(Cc+o(1))$, by
\eqref{eq:trace} and Lemma~\ref{lem:robin-layer}. This proves
\eqref{eq:robin-Mdiag}.
\end{proof}

\subsection{Tests with vanishing trace part}

Choose a cube $Q_0\subset\RR^{n-1}$ of side length $\ell_0$ containing the
projection of the support of $G|_\Gamma$ in its interior, and put
$\mathcal L:=(2\pi/\ell_0)\mathbb Z^{n-1}$.

\begin{lemma}\label{lem:robin-bessel}
There exists $C>0$ such that, for every Hilbert--Schmidt operator
$\mathcal S$ on $H_0$,
\[
\sum_{\xi\in\mathcal L}\abs{\ps{\mathcal Sg_\xi}{g_\xi}_0}^2\leq C\norm{\mathcal S}_{\mathrm{HS}}^2 .
\]
\end{lemma}

\begin{proof}
Let $f\in H_0$. Since $G$ is real valued, $\ps{f}{g_\xi}_0$ is the Fourier
coefficient on $Q_0$ of the function
$F_f(x'):=f(x',\varphi(x'))\,G(x',\varphi(x'))\,(1+\abs{\nabla\varphi(x')}^2)^{1/2}$,
extended by zero to $Q_0$. By Parseval's identity on $Q_0$,
$\sum_{\xi\in\mathcal L}\abs{\ps{f}{g_\xi}_0}^2=\ell_0^{n-1}\norm{F_f}_{L^2(Q_0)}^2
\leq C_B\norm f_{H_0}^2$. Now let $\mathcal S$ be Hilbert--Schmidt and let
$(f_i)_i$ be an orthonormal basis of $H_0$. Expanding
$\ps{\mathcal Sg}{g}_0=\sum_i\ps{g}{\mathcal S^*f_i}_0\ps{f_i}{g}_0$ and
applying the Cauchy--Schwarz inequality, \eqref{eq:robin-gbound} and the
above Bessel bound to $\mathcal S^*f_i$, we get
\[
\sum_{\xi\in\mathcal L}\abs{\ps{\mathcal Sg_\xi}{g_\xi}_0}^2
\leq C_G^2\sum_i\sum_{\xi\in\mathcal L}\abs{\ps{g_\xi}{\mathcal S^*f_i}_0}^2
\leq C_G^2C_B\norm{\mathcal S^*}_{\mathrm{HS}}^2=C_G^2C_B\norm{\mathcal S}_{\mathrm{HS}}^2 .
\qedhere
\]
\end{proof}

\begin{lemma}\label{lem:robin-tests}
There exist $t_j\to\infty$ and $\xi_j\in\mathcal L$ such that
$g_j:=g_{\xi_j}$ satisfies $\abs{\xi_j}t_j^{-1/2}\to0$ and
\begin{equation}\label{eq:robin-tests}
\lim_{j\to\infty}\ps{L_{t_j}g_j}{g_j}_0=-I,\qquad
\lim_{j\to\infty}\sqrt\kappa\,t_j\ps{\widetilde M_{\sqrt\kappa\,t_j}g_j}{g_j}_0=I_0
\quad\text{for every }\kappa>0 .
\end{equation}
\end{lemma}

\begin{proof}
Let $c\in(0,1]$ and put $C_c:=(c\ell_0/(2\pi\sqrt{n-1}))^{n-1}$. For
$t$ large, depending on $c$, the cube centered at the origin with side
length $2c\sqrt{t/(n-1)}$ contains at least $C_c\,t^{(n-1)/2}$ points
of $\mathcal L$, and these points satisfy
$\abs\xi\leq c\sqrt t$. By Lemma~\ref{lem:robin-bessel} with $\mathcal S=S_t$, one
of them satisfies
\[
\abs{\ps{S_tg_\xi}{g_\xi}_0}^2\leq C\,C_c^{-1}\,t^{-(n-1)/2}\norm{S_t}_{\mathrm{HS}}^2 ,
\]
and the right-hand side tends to zero as $t\to\infty$ by
\eqref{eq:robin-splitbounds}, since $(n-1)/2\geq1$. Taking $c=1/j$, we may
therefore choose, for each $j\in\NN$, a parameter $t_j\geq\max\{j,t_0\}$
and $\xi_j\in\mathcal L$ with $\abs{\xi_j}\leq j^{-1}\sqrt{t_j}$ and
$\abs{\ps{S_{t_j}g_j}{g_j}_0}\leq1/j$. Now let $c\in(0,1]$ and $\kappa>0$. For
$j$ large, $\sqrt\kappa\,t_j\geq t_0$, $\abs{\xi_j}\leq c\sqrt{t_j}$ and
$\abs{\xi_j}\leq c(\sqrt\kappa\,t_j)^{1/2}$. Since
$\ps{L_tg}{g}_0=t^2\ps{(M_t-\widetilde M_t)g}{g}_0-\ps{S_tg}{g}_0$ by
\eqref{eq:robin-tracepart}, Lemma~\ref{lem:robin-diagonal} at the
parameters $t_j$ and $\sqrt\kappa\,t_j$ gives
\[
\limsup_{j\to\infty}\abs{\ps{L_{t_j}g_j}{g_j}_0+I}\leq C(c+c^2),\qquad
\limsup_{j\to\infty}\Abs{\sqrt\kappa\,t_j\ps{\widetilde M_{\sqrt\kappa\,t_j}g_j}{g_j}_0-I_0}\leq Cc .
\]
Letting $c\downarrow0$ proves \eqref{eq:robin-tests}.
\end{proof}

\subsection{The limit spectral measure and conclusion}

Fix $k_0\in\NN$ such that $\lambda_k>0$ and $\tla_k>0$ for $k>k_0$. With
$t_j$ and $g_j$ as in Lemma~\ref{lem:robin-tests}, put
\[
p_{j,k}:=\abs{\ps{g_j}{\tpsi_{k,0}}_0}^2\quad(k\in\NN),\qquad
x_{j,k}:=\frac{\tla_k}{t_j^2}\quad(k>k_0).
\]
By \eqref{eq:robin-gbound}, $p_{j,k}\leq I_0\norm{\tpsi_{k,0}}_{H_0}^2$.

\begin{lemma}\label{lem:robin-measure}
We have
\begin{equation}\label{eq:robin-measure}
\lim_{j\to\infty}\frac1{t_j}\sum_{k>k_0}
\frac{x_{j,k}^{1/2}}{(1+x_{j,k})^2}\,p_{j,k}=\frac{I_0}{\pi}.
\end{equation}
\end{lemma}

\begin{proof}
\textit{Step 1: the transforms of the spectral measures.} Let $m_j$ be
the positive measure on $[0,1]$ defined by
\[
m_j:=\frac1{t_j}\sum_{k>k_0}\frac{p_{j,k}}{1+x_{j,k}}\,\delta_{y_{j,k}},
\qquad y_{j,k}:=\frac1{1+x_{j,k}}\in(0,1) .
\]
Let $\kappa>0$. By \eqref{eq:robin-quadratic} for the tilded problem,
\[
\sqrt\kappa\,t_j\ps{\widetilde M_{\sqrt\kappa\,t_j}g_j}{g_j}_0
=\sum_{k\geq1}\frac{\sqrt\kappa\,t_j\,p_{j,k}}{\tla_k+\kappa t_j^2}.
\]
The terms $k\leq k_0$ are $O(t_j^{-1})$, since $\tla_k+\kappa t_j^2\geq \kappa t_j^2/2$ for $j$
large and $p_{j,k}\leq I_0\norm{\tpsi_{k,0}}_{H_0}^2$. For $k>k_0$, since
$(1+x)/(\kappa+x)=1/(1+(\kappa-1)y)$ when $y=1/(1+x)$, the term is $\sqrt\kappa$ times
the mass of $m_j$ at $y_{j,k}$ multiplied by $1/(1+(\kappa-1)y_{j,k})$. Thus
\eqref{eq:robin-tests} gives
\begin{equation}\label{eq:robin-stieltjes}
\lim_{j\to\infty}\int_{[0,1]}\frac{\dd m_j(y)}{1+(\kappa-1)y}=\frac{I_0}{\sqrt\kappa},
\qquad \kappa>0 .
\end{equation}

\textit{Step 2: identification of the limit.} By \eqref{eq:robin-stieltjes}
with $\kappa=1$, the total masses $m_j([0,1])$ converge to $I_0$. By Helly's
selection theorem, every subsequence of $(m_j)$ has a further subsequence
converging weakly, against $C([0,1])$, to a finite positive measure $m_\infty$.
Since $y\mapsto1/(1+(\kappa-1)y)$ is continuous on $[0,1]$, the measure
$m_\infty$ satisfies \eqref{eq:robin-stieltjes} with the limit removed, for all
$\kappa>0$. For $\abs{\kappa-1}<1$, expanding both sides in powers of
$1-\kappa$ yields
\[
\int_{[0,1]}y^m\,\dd m_\infty(y)=I_0\binom{2m}{m}4^{-m}
=\frac{I_0}{\pi}\int_0^1\frac{y^m\,\dd y}{\sqrt{y(1-y)}},\qquad m\geq0,
\]
the last identity being a Beta integral. By the Weierstrass approximation
theorem, $m_\infty$ is the arcsine measure $\pi^{-1}I_0(y(1-y))^{-1/2}\dd y$.
Since this limit does not depend on the subsequence, the whole sequence
$(m_j)$ converges weakly to it.

\textit{Step 3: conclusion.} With $y=1/(1+x)$, we have
$x^{1/2}(1+x)^{-1}=(y(1-y))^{1/2}$, so that the left-hand side of
\eqref{eq:robin-measure} is the limit of
$\int_{[0,1]}(y(1-y))^{1/2}\dd m_j(y)$. The integrand is continuous on
$[0,1]$, and the limit equals $\pi^{-1}I_0\int_0^1\dd y=I_0/\pi$.
\end{proof}

\begin{proof}[Proof of Theorem~\ref{thm:robin-local}]
Let $\eta>0$. Since $\lambda_k-\tla_k=O(\lambda_k^{1/2})$, we have
$\tla_k/\lambda_k\to1$, and by \eqref{eq:delta-half} there exists
$k_\eta\geq k_0$ such that $b_k:=\tla_k^{-1/2}(\lambda_k-\tla_k)$ lies in
$[\delta_{1/2}^--\eta,\delta_{1/2}^++\eta]$ for $k>k_\eta$. For $t\geq t_0$ and
$k>k_\eta$, put $x:=\tla_k/t^2$. Since $\lambda_k+t^2=(\tla_k+t^2)/\varpi_{t,k}$,
the coefficient in \eqref{eq:robin-ldiag} reads
\[
-\ell_{t,k}=\varpi_{t,k}\,b_k\,\frac{x^{1/2}}{t(1+x)^2}.
\]
As $\abs{\varpi_{t,k}-1}\leq\omega(t)$ and $\abs{b_k}\leq\delta_{1/2}+\eta$, we
get $\abs{\varpi_{t,k}b_k-b_k}\leq\omega(t)(\delta_{1/2}+\eta)$. For $k\leq k_\eta$,
we have $\abs{\ell_{t,k}}\leq4t^{-2}\abs{\lambda_k-\tla_k}$ and
$p_{j,k}\leq I_0\norm{\tpsi_{k,0}}_{H_0}^2$, so that these finitely many
terms tend to zero at $t=t_j$, and so do the terms $k_0<k\leq k_\eta$ of
\eqref{eq:robin-measure}. Summing over $k$ in \eqref{eq:robin-ldiag} at
$t=t_j$, $g=g_j$, and using $\omega(t_j)\to0$, \eqref{eq:robin-tests} and
\eqref{eq:robin-measure}, we obtain
\[
(\delta_{1/2}^--\eta)\frac{I_0}{\pi}\leq I\leq(\delta_{1/2}^++\eta)\frac{I_0}{\pi}.
\]
Letting $\eta\downarrow0$ gives \eqref{eq:robin-goal} for every admissible
cylinder $U$ and every real valued $G\in C_c^\infty(U)$, and
Lemma~\ref{lem:robin-amplitude} gives \eqref{eq:robin-stab}. Since
$\abs{\delta_{1/2}^\pm}\leq\delta_{1/2}$, this implies
$\norm{\alpha-\tal}_{L^\infty(\Gamma_0)}\leq\delta_{1/2}/\pi$, and the last
assertion is the case $\delta_{1/2}^\pm=0$.
\end{proof}

\begin{proof}[Proof of Corollary~\ref{cor:robin}]
Take $\Gamma_0=\Gamma$ in Theorem~\ref{thm:robin-local}; if $\delta_\lambda<\infty$,
then $\delta_{1/2}=0$. Let $q-\tq\in L^n(\Omega)$. If
$\alpha-\tal\in L^\infty(\Gamma)$, then $\delta_{1/2}<\infty$ by
Proposition~\ref{prop:gap}. If $\delta_{1/2}<\infty$, then
$\alpha-\tal\in L^\infty(\Gamma)$ and
$B:=\norm{\alpha-\tal}_{L^\infty(\Gamma)}\leq\delta_{1/2}/\pi
\leq2B/\pi$ by Theorem~\ref{thm:robin-local} and
Proposition~\ref{prop:gap}, so that $B=0$.
\end{proof}

\section{Recovery of the potential}\label{sec:proof}

Throughout this section, $q,\tq\in L^{n/2}(\Omega,\RR)$, the Robin
coefficients $\alpha,\tal\in L^s(\Gamma,\RR)$ satisfy \eqref{eq:alpha},
and we assume that $\alpha=\tal$. This equality follows from
Corollary~\ref{cor:robin} under the spectral hypotheses of
Theorem~\ref{thm:main} or Theorem~\ref{thm:stab}. We put $\theta_n:=0$
if $n\geq4$ and $\theta_n:=1/2$ if $n=3$. This is the value of
\eqref{eq:theta} for $r=n/2$, and $p_{\theta_n}\leq n/2$. We write
$\rho=q-\tq$, with $\rho^0$ and $\widehat{\rho^0}$ as in
Section~\ref{sec:stab}.

For $\lambda\in\CC$, let
\[
\frb_\lambda(u,v) := \fra(u,\overline{v}) - \lambda (u,\overline{v})
= \int_\Omega \left( \nabla u \cdot \nabla v + (q-\lambda) u v \right) \dd x
+ \int_\Gamma \alpha u v\, \dd\sigma, \quad u,\, v \in V,
\]
and define $\tfrb_\lambda$ in the same way with $(\tq,\tal)$. These bilinear
forms are symmetric. For $\lambda\in\CC\setminus\sigma(A)$,
$f\in L^{p_\theta}(\Omega)$ with $\theta\in[0,1]$, and $g\in L^2(\Gamma)$,
replacing $v$ by $\overline v$ in \eqref{eq:w} and \eqref{eq:bvp} gives
\begin{equation}\label{eq:bil}
\frb_\lambda(R_\lambda f,v) = \int_\Omega f v\, \dd x
\quad \text{and} \quad
\frb_\lambda \left( u_\lambda(g),v \right) = \int_\Gamma g v\, \dd\sigma,
\quad v \in V,
\end{equation}
and, by Lemma~\ref{lem:formnorm}, $R_\lambda f$ and $u_\lambda(g)$ are
the unique elements of $V$ with these properties. The analogous statements
hold for $\tfrb_\lambda$ when $\lambda\in\CC\setminus\sigma(\tA)$.

\subsection{Geometric optics functions}\label{sec:cgo}

We use the spectral parameter $\lambda_\tau=(\tau+i b_0)^2$ of
Section~\ref{sec:prel}, with $b_0\in(0,1]$ fixed. In this section the
constants may depend on $n$, $\Omega$, $s$, the coefficients $q$, $\tq$
and $\alpha$, and on $b_0$, unless indicated otherwise. Fix $\xi\in\RR^n$ and choose
$\eta\in\Sp$ with $\eta\cdot\xi=0$. For $\tau\geq \tau_0:=\max(2,\abs{\xi})$, let
$z_\tau$ be the square root of $(\tau+ib_0)^2-\abs\xi^2/4$ with positive real
part. The real part of $z_\tau^2$ is at least $\tau^2/2$ and
$\re z_\tau\,\im z_\tau=b_0\tau$. Hence $\re z_\tau\geq\tau/\sqrt2$,
\begin{equation}\label{eq:imz}
0<\im z_\tau\leq\sqrt2\,b_0,\qquad \abs{z_\tau}\leq2\tau,
\end{equation}
uniformly in $\xi$ and $\eta$. Define two plane waves on $\RR^n$ by
\begin{equation}\label{eq:e}
e_\tau(x)=\exp\!\bigl(i(z_\tau\eta-\xi/2)\cdot x\bigr),\qquad
\es(x)=\exp\!\bigl(-i(z_\tau\eta+\xi/2)\cdot x\bigr).
\end{equation}
Since $\eta\cdot\xi=0$, the bilinear square of either wave vector is
$z_\tau^2+\abs\xi^2/4=\lambda_\tau$. Hence
\begin{equation}\label{eq:helm}
(-\Delta-\lambda_\tau)e_\tau=(-\Delta-\lambda_\tau)\es=0\qquad\text{in }\RR^n,
\end{equation}
and the product is exactly
\begin{equation}\label{eq:prod}
e_\tau(x)\es(x)=e^{-i\xi\cdot x},\qquad x\in\RR^n.
\end{equation}
By \eqref{eq:imz}, their supremum norms satisfy
\begin{equation}\label{eq:bound}
\max\{\norm{e_\tau}_{L^\infty(\Omega)},\norm{\es}_{L^\infty(\Omega)}\}
\leq \exp(\sqrt{2}\,b_0d_\Omega),\qquad
d_\Omega:=\max_{x\in\overline\Omega}\abs{x}.
\end{equation}
The corresponding Robin data are
\begin{equation}\label{eq:data}
g_\tau=\partial_\nu e_\tau+\alpha e_\tau,\qquad
h_\tau=\partial_\nu\es+\alpha\es\quad\text{on }\Gamma.
\end{equation}
Since the wave vectors have modulus at most $3\tau$, the normal derivatives
in \eqref{eq:data} are bounded by $3\tau\exp(\sqrt2\,b_0d_\Omega)$. As
$\alpha\in L^2(\Gamma)$, we get
\begin{equation}\label{eq:gh}
\norm{g_\tau}_{L^2(\Gamma)}+\norm{h_\tau}_{L^2(\Gamma)}\leq C\tau.
\end{equation}
Since $p_{\theta_n}\leq n/2$, \eqref{eq:bound} gives
\begin{equation}\label{eq:qe}
\norm{q e_\tau}_{L^{p_{\theta_n}}(\Omega)}
+\norm{q \es}_{L^{p_{\theta_n}}(\Omega)}
+\norm{\tq e_\tau}_{L^{p_{\theta_n}}(\Omega)}
+\norm{\tq \es}_{L^{p_{\theta_n}}(\Omega)}\leq C.
\end{equation}
The constants in \eqref{eq:gh} and \eqref{eq:qe} are independent of
$\tau$, $\xi$, and the choice of $\eta$.

Unlike the waves of \cite[Sections~2.1 and~2.2]{CMS26}, with real directions and
$b_0=1$, these give the exact product \eqref{eq:prod}, allow $b_0\to0$,
which yields the constant $\abs\Omega$ in
Proposition~\ref{prop:asym-fourier}, and take the form
\eqref{eq:waves-omega} used for averaging in Section~\ref{sec:average}.

\subsection{An integral identity}\label{sec:identity}

Put
\begin{equation}\label{eq:wdef}
w_\tau=R_{\lambda_\tau}(q e_\tau),\qquad
\tw_\tau=\widetilde R_{\lambda_\tau}(\tq e_\tau),\qquad
\tw_\tau^\sharp=\widetilde R_{\lambda_\tau}(\tq\es),
\end{equation}
where $\widetilde R_\lambda$ is the variational resolvent of the second
operator, and
\begin{equation}\label{eq:udef}
u_\tau=u_{\lambda_\tau}(g_\tau),\qquad
\tu_\tau=\tu_{\lambda_\tau}(g_\tau),\qquad
\tv_\tau=\tu_{\lambda_\tau}(h_\tau).
\end{equation}

\begin{lemma}\label{lem:id}
For $\tau\geq\tau_0$ one has
\begin{equation}\label{eq:dec}
u_\tau=e_\tau-w_\tau,\qquad
\tu_\tau=e_\tau-\tw_\tau,\qquad
\tv_\tau=\es-\tw_\tau^\sharp,
\end{equation}
and
\begin{equation}\label{eq:id}
\widehat{\rho^0}(\xi)
=\int_\Omega (q w_\tau-\tq\tw_\tau)\es\,\dd x
-\int_\Gamma(u_\tau-\tu_\tau)h_\tau\,\dd\sigma.
\end{equation}
\end{lemma}

\begin{proof}
We drop the subscript $\tau$. Since $e$ and $\es$ are smooth and satisfy
\eqref{eq:helm}, Green's formula gives, for $v\in V$,
\begin{equation}\label{eq:id1}
\frb_\lambda(e,v)=\int_\Omega qev\,\dd x+\int_\Gamma g v\,\dd\sigma,\qquad
\frb_\lambda(\es,v)=\int_\Omega q\es v\,\dd x+\int_\Gamma h v\,\dd\sigma ,
\end{equation}
and the same formulas hold for $\tfrb_\lambda$ with $\tq$ in place of $q$,
because the Robin coefficient is common. By \eqref{eq:bil}, the first
identity reads $\frb_\lambda(e-w,v)=\int_\Gamma gv\,\dd\sigma$, whence $u=e-w$;
the two other identities of \eqref{eq:dec} are obtained in the same way.
Next, by symmetry and \eqref{eq:bil}, both $\frb_\lambda(\es,u)$ and
$\tfrb_\lambda(\es,\tu)$ are equal to $\int_\Gamma g\es\,\dd\sigma$. Computing
them with the second identity of \eqref{eq:id1} and subtracting, we get
\[
\int_\Omega(q u-\tq\tu)\es\,\dd x+\int_\Gamma(u-\tu)h\,\dd\sigma=0.
\]
Since $qu-\tq\tu=\rho e-qw+\tq\tw$ by \eqref{eq:dec}, \eqref{eq:prod} gives
\eqref{eq:id}.
\end{proof}

\subsection{Estimates for the volume and spectral terms}\label{sec:asym}

\noindent\textit{The volume remainder.}
When $n\geq4$, so that $\theta_n=0$, H\"older's inequality, \eqref{eq:res1}
and \eqref{eq:qe} give
\begin{equation}\label{eq:rembound}
\Abs{\int_\Omega (q w_\tau-\tq\tw_\tau)\es\,\dd x}\leq C \tau^{-1}.
\end{equation}

When $n=3$, so that $\theta_n=1/2$, let $q_m:=q\mathbf{1}_{\{\abs q\leq m\}}$ for
$m\geq1$, and split $w_\tau$ into $R_{\lambda_\tau}(q_m e_\tau)$ and
$R_{\lambda_\tau}((q-q_m)e_\tau)$. For the first term, \eqref{eq:res2} and
\eqref{eq:res3} with $\theta=0$ give an $L^2$ bound $Cm\tau^{-1}$ and an $H^1$
bound $Cm$; by the embedding of $V$ into $L^6(\Omega)$ and interpolation, its
$L^3$ norm is at most $Cm\tau^{-1/2}$. The second term has $L^3$ norm at most
$C\mathfrak w_q(m)$ by \eqref{eq:res1} with $\theta=1/2$. Therefore
\[
\norm{w_\tau}_{L^3(\Omega)}\leq C\bigl(m\tau^{-1/2}+\mathfrak w_q(m)\bigr),
\qquad m\geq1,
\]
and the same estimate holds for $\tw_\tau$ with $\tq$ in place of $q$.
Letting first $\tau\to\infty$ and then $m\to\infty$, we see that $w_\tau$
and $\tw_\tau$ tend to zero in $L^3(\Omega)$, uniformly over all waves with
$\tau\geq\tau_0$. By H\"older's inequality and \eqref{eq:bound} when $n=3$,
and by \eqref{eq:rembound} when $n\geq4$, we obtain in both cases, uniformly
over these waves,
\begin{equation}\label{eq:lim2}
\lim_{\tau\to\infty}\int_\Omega(qw_\tau-\tq\tw_\tau)\es\,\dd x=0 .
\end{equation}

\medskip
\noindent\textit{The spectral decomposition.}
Assume that $\delta_\lambda$ and $\delta_\psi$ are finite. For $N\in\NN$,
put $\delta_N:=\sup_{k\ge N}\abs{\lambda_k-\tla_k}$, which decreases to
$\delta$ as $N\to\infty$. For $\tau\ge\tau_0$ and $k\in\NN$, set
\[
d_k(\tau) := \ps{g_\tau}{\psi_k}_\Gamma
\int_\Gamma \psi_k h_\tau\, \dd\sigma, \qquad
\widetilde{d}_k(\tau) := \ps{g_\tau}{\tpsi_k}_\Gamma
\int_\Gamma \tpsi_k h_\tau\, \dd\sigma.
\]
By \eqref{eq:series}, applied to $u_\tau$ and to $\tu_\tau$, we have
\[
\int_\Gamma \left( u_\tau - \tu_\tau \right) h_\tau\, \dd\sigma
= \sum_{k \geq 1} \left( \frac{d_k(\tau)}{\lambda_k - \lambda_\tau}
- \frac{\widetilde{d}_k(\tau)}{\tla_k - \lambda_\tau} \right).
\]
Writing each term as
\[
\frac{d_k(\tau) - \widetilde{d}_k(\tau)}{\lambda_k - \lambda_\tau}
+ \frac{(\tla_k - \lambda_k)\, \widetilde{d}_k(\tau)}
{(\lambda_k - \lambda_\tau)(\tla_k - \lambda_\tau)},
\]
we get for every $N \in \NN$ that
\begin{equation}\label{eq:split}
\int_\Gamma \left( u_\tau - \tu_\tau \right) h_\tau\, \dd\sigma
= I_N(\tau) + J_N(\tau) + K_N(\tau),
\end{equation}
where
\begin{align*}
I_N(\tau) & := \sum_{k=1}^{N-1} \left(
\frac{d_k(\tau)}{\lambda_k - \lambda_\tau}
- \frac{\widetilde{d}_k(\tau)}{\tla_k - \lambda_\tau} \right), \\
J_N(\tau) & := \sum_{k \geq N} (\tla_k - \lambda_k)\,
\frac{\tla_k - \lambda_\tau}{\lambda_k - \lambda_\tau}\,
\frac{\ps{g_\tau}{\tpsi_k}_\Gamma}{\tla_k - \lambda_\tau}\,
\frac{1}{\tla_k - \lambda_\tau} \int_\Gamma \tpsi_k h_\tau\, \dd\sigma, \\
K_N(\tau) & := \sum_{k \geq N}
\frac{d_k(\tau) - \widetilde{d}_k(\tau)}{\lambda_k - \lambda_\tau},
\end{align*}
with $I_1(\tau)=0$. The splitting holds first for finite partial sums; the
series $J_N(\tau)$ and $K_N(\tau)$ converge absolutely by the estimates
below. The term $I_N$ contains finitely many modes and vanishes after
averaging over frequencies, $J_N$ carries the eigenvalue gaps and produces
the bound $\abs\Omega\delta$, and $K_N$ carries the trace differences and
is small after averaging.

\smallskip
\noindent\textit{The eigenvalue part.} By Lemma~\ref{lem:bvp}(a), applied
to $\tu_\tau$ and to $\tv_\tau$,
\[
\frac{\ps{g_\tau}{\tpsi_k}_\Gamma}{\tla_k - \lambda_\tau}
= (\tu_\tau,\tphi_k), \qquad
\frac{1}{\tla_k - \lambda_\tau} \int_\Gamma \tpsi_k h_\tau\, \dd\sigma
= (\tv_\tau,\overline{\tphi_k}),
\quad k \in \NN.
\]
Since $\abs{\lambda_k-\lambda_\tau}\geq \im\lambda_\tau=2b_0\tau$, we have
\begin{equation}\label{eq:ratio}
\Abs{\frac{\tla_k - \lambda_\tau}{\lambda_k - \lambda_\tau}}
\leq 1 + \frac{\delta_N}{2b_0\tau}, \quad k \geq N.
\end{equation}
As $\{ \tphi_k\}$ and $\{ \overline{\tphi_k}\}$ are orthonormal bases of $H$,
the Cauchy--Schwarz inequality and Parseval's identity yield
\begin{equation}\label{eq:J1}
\abs{J_N(\tau)} \leq \delta_N \left(1+\frac{\delta_N}{2b_0\tau}\right)
\norm{\tu_\tau}_H \norm{\tv_\tau}_H.
\end{equation}
By \eqref{eq:dec}, \eqref{eq:res2} with $\theta=\theta_n$, and \eqref{eq:qe},
\begin{equation}\label{eq:incident-limit}
\norm{\tu_\tau-e_\tau}_H+\norm{\tv_\tau-\es}_H\leq C\tau^{-1+\theta_n},
\end{equation}
and in particular, by \eqref{eq:bound},
\begin{equation}\label{eq:uvH}
\norm{\tu_\tau}_H+\norm{\tv_\tau}_H\leq C .
\end{equation}

\smallskip
\noindent\textit{The trace part.}
Let $v_\tau:=u_{\lambda_\tau}(h_\tau)$. The proof of \eqref{eq:dec} also gives
$v_\tau=\es-R_{\lambda_\tau}(q\es)$, and hence
\begin{equation}\label{eq:vH}
\norm{v_\tau}_H\leq C.
\end{equation}
Write $\Theta_k:=\psi_k-\tpsi_k$ and
$s_N:=\bigl(\sum_{k\ge N}\norm{\Theta_k}_{L^2(\Gamma)}^2\bigr)^{1/2}$, so that
$s_1=\delta_\psi$ and $s_N\to0$. Expanding $d_k-\widetilde d_k$ and applying
Lemma~\ref{lem:bvp}(a) to $v_\tau$ and to $\tu_\tau$, we obtain
\begin{equation}\label{eq:Kfactor}
\frac{d_k(\tau)-\widetilde d_k(\tau)}{\lambda_k-\lambda_\tau}
=\ps{g_\tau}{\Theta_k}_\Gamma\, (v_\tau,\overline{\phi_k})
+\frac{\tla_k-\lambda_\tau}{\lambda_k-\lambda_\tau}\,
(\tu_\tau,\tphi_k)\int_\Gamma \Theta_kh_\tau\,\dd\sigma .
\end{equation}
By \eqref{eq:Kfactor}, the Cauchy--Schwarz inequality, Parseval's
identity, \eqref{eq:ratio}, \eqref{eq:uvH} and \eqref{eq:vH},
\begin{equation}\label{eq:Kpairings}
\abs{K_N(\tau)}^2 \le C\left(1+\frac{\delta_N}{2b_0\tau}\right)^2
\sum_{k\ge N}\left(
  \abs{\ps{g_\tau}{\Theta_k}_\Gamma}^2
  +\left|\int_\Gamma \Theta_k h_\tau\,\dd\sigma\right|^2
 \right),
\end{equation}
By \eqref{eq:gh}, the sum on the right-hand side is at most
$C\tau^2s_N^2$. This loss of a factor $\tau$ is compensated in the next
subsection by averaging over a set of frequencies.

\subsection{Averaging the boundary tests}\label{sec:average}

\begin{lemma}\label{lem:fourier-trace}
For $T\geq2$ and $f\in L^2(\Gamma)$,
\begin{equation}\label{eq:fourier-trace}
\int_{\abs{\omega}\leq 2T}
 \left|\int_\Gamma f(x)e^{-i\omega\cdot x}\,\dd\sigma(x)\right|^2
 \dd\omega\leq C_1 T\norm{f}_{L^2(\Gamma)}^2,
 \qquad C_1:=5(2\pi)^nC_\Gamma .
\end{equation}
\end{lemma}

\begin{proof}
Let $B_{2T}:=\{\abs\omega\leq2T\}$. For $F\in L^2(B_{2T})$, put
$v_F(x):=\int_{B_{2T}}F(\omega)e^{i\omega\cdot x}\,\dd\omega$. By Plancherel's
theorem,
\[
\norm{v_F}_{L^2(\RR^n)}=(2\pi)^{n/2}\norm F_{L^2(B_{2T})},\qquad
\norm{\nabla v_F}_{L^2(\RR^n)^n}\leq2T(2\pi)^{n/2}\norm F_{L^2(B_{2T})}.
\]
Applying \eqref{eq:gris} with $\varepsilon=T^{-2}$ to $v_F$, we get
$\norm{v_{F|\Gamma}}_{L^2(\Gamma)}^2\leq C_1 T\norm F_{L^2(B_{2T})}^2$. By
Fubini's theorem, the adjoint of the map $F\mapsto v_{F|\Gamma}$ is the map
$f\mapsto\int_\Gamma f(x)e^{-i\omega\cdot x}\,\dd\sigma(x)$, $\omega\in B_{2T}$,
and \eqref{eq:fourier-trace} follows.
\end{proof}

\smallskip
\noindent\textit{The set of frequencies.} Fix $\xi_0\in\RR^n$ and
$\varepsilon\in(0,1]$. For $T\geq\max(2,\abs{\xi_0})$, set
\[
\Xi_T:=\{\omega=t\eta:\ T\leq t\leq 2T,\ \eta\in\Sp,\
                      \abs{\eta\cdot\xi_0}<\varepsilon\}.
\]
The set of directions in this definition is a nonempty open subset of
$\Sp$, so that $|\Xi_T|=c_{\xi_0,\varepsilon}T^n$ for some
$c_{\xi_0,\varepsilon}>0$. Let $\mu_T$ be the probability measure
$|\Xi_T|^{-1}\,\dd\omega$ on $\Xi_T$. For $\omega=t\eta\in \Xi_T$, define
\[
\xi(\omega):=\xi_0-(\eta\cdot\xi_0)\eta,\qquad
\tau=\tau(\omega):=t\sqrt{1+\frac{|\xi(\omega)|^2}{4(t^2+b_0^2)}} .
\]
Then $\xi(\omega)\cdot\eta=0$, $\abs{\xi(\omega)}\leq\abs{\xi_0}$,
$\abs{\xi(\omega)-\xi_0}<\varepsilon$ and $t\leq\tau\leq\sqrt{2}\,t$, so that
Section~\ref{sec:cgo} applies with $\xi=\xi(\omega)$, this $\eta$ and this
$\tau$. A direct computation shows that
$(t+ib_0\tau/t)^2=(\tau+ib_0)^2-\abs{\xi(\omega)}^2/4$, so that
$z_\tau=t+ib_0\tau/t$ and the waves \eqref{eq:e} read
\begin{equation}\label{eq:waves-omega}
e_\tau(x)=e^{i\omega\cdot x}e^{\zeta(\omega)\cdot x},\qquad
\es(x)=e^{-i\omega\cdot x}e^{\zeta^\sharp(\omega)\cdot x},
\end{equation}
with $\zeta(\omega):=-(b_0\tau/t)\eta-i\xi(\omega)/2$ and
$\zeta^\sharp(\omega):=(b_0\tau/t)\eta-i\xi(\omega)/2$. We write
$g_\omega,h_\omega$ for the data \eqref{eq:data} of these waves, and
$I_N(\omega),J_N(\omega),K_N(\omega)$ for the terms of \eqref{eq:split}
evaluated with the same parameters. These terms are measurable as pointwise
limits of continuous finite sums.

\begin{lemma}[Averaged Robin pairings]\label{lem:avg-boundary-tests}
For the tests above and every $f\in L^2(\Gamma)$,
\begin{equation}\label{eq:avg-boundary-tests}
\int_{\Xi_T}\left(
 \left|\ps{g_\omega/\tau}{f}_\Gamma\right|^2+
 \left|\int_\Gamma f h_\omega/\tau\,\dd\sigma\right|^2
\right)\dd\mu_T
\leq C_{\xi_0,\varepsilon}\bigl(T^{1-n}+T^{-2}\bigr)
           \norm f_{L^2(\Gamma)}^2.
\end{equation}
The constant may also depend on $\Omega$ and $\norm{\alpha}_{L^2(\Gamma)}$,
and it is independent of $T$ and $f$.
\end{lemma}

\begin{proof}
We treat the first pairing; the second one is similar. By
\eqref{eq:waves-omega}, $\partial_\nu e_\tau/\tau$ is a sum of the terms
$c_j(\omega)\nu_je^{i\omega\cdot x}e^{\zeta(\omega)\cdot x}$, $j=1,\ldots,n$, with
$\abs{c_j(\omega)}\leq3$ by \eqref{eq:imz}, and the components of
$\zeta(\omega)$ are bounded by $a_0:=\sqrt{2}+\abs{\xi_0}/2$. Expanding
$e^{\zeta(\omega)\cdot x}=\sum_{\iota}\zeta(\omega)^\iota x^\iota/\iota!$ over the
multi-indices $\iota\in(\NN\cup\{0\})^n$, we write
$\ps{\partial_\nu e_\tau/\tau}{f}_\Gamma$ as a series of Fourier integrals
on $\Gamma$ of the densities $x^\iota\nu_j\overline f$, which do not depend
on $\omega$ and have $L^2(\Gamma)$ norms at most
$d_\Omega^{\abs\iota}\norm f_{L^2(\Gamma)}$. By Lemma~\ref{lem:fourier-trace}
and Minkowski's inequality in $L^2(\Xi_T,\dd\omega)$,
\[
\Bigl\|\ps{\partial_\nu e_\tau/\tau}{f}_\Gamma\Bigr\|_{L^2(\Xi_T,\dd\omega)}
\leq3n(C_1 T)^{1/2}e^{na_0d_\Omega}\norm f_{L^2(\Gamma)} .
\]
Squaring and dividing by $|\Xi_T|=c_{\xi_0,\varepsilon}T^n$ gives the term
$T^{1-n}$. The part containing $\alpha$ is bounded pointwise by
$T^{-1}e^{\sqrt2d_\Omega}\norm{\alpha}_{L^2(\Gamma)}\norm f_{L^2(\Gamma)}$, by
\eqref{eq:bound}, which gives the term $T^{-2}$.
\end{proof}

\smallskip
\noindent\textit{The averaged trace and finite parts.} Since
$\tau\leq2\sqrt{2}\,T$ and $\delta_N\leq\delta_\lambda$, we can integrate
\eqref{eq:Kpairings} with respect to $\mu_T$, interchange sum and integral by
Tonelli's theorem, and apply Lemma~\ref{lem:avg-boundary-tests} to each
$f=\Theta_k$. This gives
\begin{equation}\label{eq:avg-K}
\int_{\Xi_T}|K_N(\omega)|^2\,\dd\mu_T
 \leq C_{\xi_0,\varepsilon,b_0}\bigl(1+T^{3-n}\bigr)s_N^2 ,
\end{equation}
with a constant which also depends on $\delta_\lambda$, through the factor
$(1+\delta_N/(2b_0\tau))^2\leq(1+\delta_\lambda/(2b_0))^2$, but is
independent of $N$ and $T$; note that $1+T^{3-n}\leq2$ for
$n\geq3$. For a fixed index $k$, both $|\lambda_k-\lambda_\tau|$ and
$|\tla_k-\lambda_\tau|$ are at least $\tau^2/2$ for large $T$. Each summand
of $I_N$ is the difference of two fractions, which we bound separately:
each of them is at most twice the product of the pairings of its own trace,
$\psi_k$ or $\tpsi_k$, with $g_\omega/\tau$ and $h_\omega/\tau$. The second
pairing is bounded by \eqref{eq:gh}, and the first one tends to zero in
$L^2(\Xi_T,\dd\mu_T)$ by Lemma~\ref{lem:avg-boundary-tests}. Since the number
of summands is fixed,
\begin{equation}\label{eq:avg-I}
\lim_{T\to\infty}\norm{I_N}_{L^2(\Xi_T,\dd\mu_T)}=0
\qquad\text{for each fixed }N.
\end{equation}

\subsection{The asymptotic Fourier bound and uniqueness}\label{sec:end}

\begin{proposition}\label{prop:asym-fourier}
Let $q$, $\tq$, $\alpha$ and $\tal$ be as in Theorem~\ref{thm:main}, with
$\alpha=\tal$, and assume that $\delta_\lambda$ and $\delta_\psi$ are
finite. Then
\[
\sup_{\xi\in\RR^n}|\widehat{\rho^0}(\xi)|\leq\abs{\Omega}\delta ,
\qquad \delta=\limsup_{k\to\infty}|\lambda_k-\tla_k| .
\]
The constant $\abs{\Omega}$ is optimal.
\end{proposition}

\begin{proof}
Let $\xi_0\in\RR^n$, fix $\varepsilon\in(0,1]$, $b_0\in(0,1]$ and $N\in\NN$, and
put $B(b_0):=\abs{\Omega}\exp(2\sqrt{2}\,b_0d_\Omega)$.

\textit{Step 1: averaging the identity.} By \eqref{eq:bound},
$\norm{e_\tau}_H\norm{\es}_H\leq B(b_0)$, and by \eqref{eq:incident-limit}
the functions $\tu_\tau$ and $\tv_\tau$ approach $e_\tau$ and $\es$ in $H$,
uniformly over the waves. Hence \eqref{eq:J1} gives
$\limsup_{T\to\infty}\sup_{\omega\in \Xi_T}|J_N(\omega)|\leq B(b_0)\delta_N$. We
take absolute values in \eqref{eq:id} and \eqref{eq:split}, and average over
$\Xi_T$. The volume term tends to zero uniformly by \eqref{eq:lim2}, and
\eqref{eq:avg-I}, \eqref{eq:avg-K} and the Cauchy--Schwarz inequality give
\[
\limsup_{T\to\infty}\int_{\Xi_T}
|\widehat{\rho^0}(\xi(\omega))|\,\dd\mu_T
 \leq B(b_0)\delta_N+C_{\xi_0,\varepsilon,b_0}s_N.
\]

\textit{Step 2: limits.} Since $\rho^0\in L^1(\RR^n)$, its Fourier transform
is continuous. Let
$\operatorname{osc}_{\xi_0}(\varepsilon):=\sup_{|\xi-\xi_0|\leq\varepsilon}
|\widehat{\rho^0}(\xi)-\widehat{\rho^0}(\xi_0)|$. As
$\abs{\xi(\omega)-\xi_0}<\varepsilon$, the average in Step~1 is at least
$|\widehat{\rho^0}(\xi_0)|-\operatorname{osc}_{\xi_0}(\varepsilon)$. Letting $N\to\infty$, so that
$\delta_N\downarrow\delta$ and $s_N\to0$, then $\varepsilon\downarrow0$, so
that $\operatorname{osc}_{\xi_0}(\varepsilon)\to0$, and finally $b_0\downarrow0$, so that
$B(b_0)\to\abs\Omega$, we obtain $|\widehat{\rho^0}(\xi_0)|\leq\abs\Omega\delta$.

\textit{Step 3: optimality.} Take $q=0$, $\tq=c$ with $c\ne0$, and
$\alpha=\tal=0$. The operators differ by $c$ times the
identity, so the ordered eigenvalues differ by $c$ and the eigenbases may be
chosen identical. Thus $\delta_\psi=0$, $\delta=|c|$, and
$|\widehat{\rho^0}(0)|=\abs{\Omega}|c|$. As
$\norm{q-\tq}_{L^r(\Omega)}=\abs c\,\abs\Omega^{1/r}$, this example
satisfies \eqref{eq:apriori} for small $\abs c$.
\end{proof}

\begin{proof}[Proof of Theorem~\ref{thm:main}]
Under \eqref{eq:hyp}, we have $\delta_\lambda,\delta_\psi<\infty$ and
$\delta=0$. Corollary~\ref{cor:robin} gives $\alpha=\tal$, and
Proposition~\ref{prop:asym-fourier} gives $\widehat{\rho^0}=0$. By the
injectivity of the Fourier transform on $L^1(\RR^n)$, $q=\tq$ almost
everywhere in $\Omega$.
\end{proof}

\section{Stability from asymptotic spectral data}\label{sec:stabproof}

In this section we prove Theorem~\ref{thm:stab}. Its hypotheses imply
$\delta_\lambda<\infty$ and $\delta_\psi<\infty$. Corollary~\ref{cor:robin}
therefore gives $\alpha=\tal$, and Proposition~\ref{prop:asym-fourier} gives
\eqref{eq:stab1}. It remains to prove \eqref{eq:stab2}. We use the notation
\[
\Phi(\xi):=\widehat{\rho^0}(\xi),\qquad
\Psi_R:=\sup_{\abs{\xi}\leq R}\abs{\Phi(\xi)},\qquad
\mathcal D:=\norm{\rho^0}_{H^{-1}(\RR^n)} .
\]

\subsection{From Fourier bounds to a Sobolev norm}\label{sec:split}

Let $\theta$ be as in \eqref{eq:theta}. Then $p_\theta\leq r$, since
$p_\theta=2\leq r$ when $\theta=0$ and $p_\theta=r$ when $\theta>0$. Hence
\eqref{eq:apriori} gives $\norm{\rho^0}_{L^{p_\theta}(\RR^n)}\leq CM$, where,
here and below, the constants depend only on $n$, $\Omega$ and $r$. By
H\"older's inequality, interpolation with
$1/p_\theta^*=(1-\theta)/2+\theta/p^*$, and the Sobolev inequality in
$\RR^n$, we have
\begin{equation}\label{eq:interp}
\Abs{\int_{\RR^n}\rho^0 h\,\dd x}
\leq CM\norm{h}_{L^2(\RR^n)}^{1-\theta}
\norm{\nabla h}_{L^2(\RR^n)^n}^{\theta},\qquad h\in H^1(\RR^n).
\end{equation}

\begin{lemma}\label{lem:split}
For every $R>0$,
\begin{equation}\label{eq:opt}
\mathcal D\leq C\bigl(\Psi_R R^{(n-2)/2}+MR^{-(1-\theta)}\bigr).
\end{equation}
\end{lemma}

\begin{proof}
Let $f\in H^1(\RR^n)$ and write $f=f_R+h_R$, with
$\widehat{f_R}=\mathbf{1}_{\{\abs{\xi}\leq R\}}\widehat f$. Since
$\widehat{f_R}$ is integrable, Fourier inversion gives a continuous
representative of $f_R$, and Fubini's theorem, using
$\rho^0\in L^1(\RR^n)$, yields
\[
\int_{\RR^n}\rho^0 f_R\,\dd x
=(2\pi)^{-n}\int_{\abs{\xi}\leq R}\widehat f(\xi)\Phi(-\xi)\,\dd\xi .
\]
By the Cauchy--Schwarz inequality and Plancherel's theorem,
\[
\Abs{\int_{\RR^n}\rho^0 f_R\,\dd x}
\leq C\Psi_R
\left(\int_{\abs{\xi}\leq R}\frac{\dd\xi}{1+\abs{\xi}^2}\right)^{1/2}
\norm{f}_{H^1(\RR^n)}
\leq C\Psi_RR^{(n-2)/2}\norm{f}_{H^1(\RR^n)} ,
\]
where the last inequality follows in polar coordinates from
$\int_0^Rs^{n-1}(1+s^2)^{-1}\dd s\leq R^{n-2}/(n-2)$, valid for $n\geq3$ and
$R>0$. Moreover, Plancherel's theorem gives
$\norm{h_R}_{L^2(\RR^n)}\leq R^{-1}\norm{\nabla f}_{L^2(\RR^n)^n}$ and
$\norm{\nabla h_R}_{L^2(\RR^n)^n}\leq\norm{\nabla f}_{L^2(\RR^n)^n}$, so that
\eqref{eq:interp} bounds $\abs{\int_{\RR^n}\rho^0h_R\,\dd x}$ by
$CMR^{-(1-\theta)}\norm{f}_{H^1(\RR^n)}$. Taking the supremum over the unit
ball of $H^1(\RR^n)$ gives \eqref{eq:opt}.
\end{proof}

\subsection{Completion of the proof}\label{sec:stab23}

By \eqref{eq:stab1} and \eqref{eq:opt},
\[
\mathcal D\leq C\bigl(\delta R^{(n-2)/2}+MR^{-(1-\theta)}\bigr),\qquad R>0 .
\]
If $\delta=0$, we let $R\to\infty$. If $\delta>0$, we choose
$R=(M/\delta)^{2/(n-2\theta)}$, so that both terms on the right-hand side are
equal to $M^{1-b}\delta^b$, with $b$ given by \eqref{eq:stabexp}. This
gives \eqref{eq:stab2}, the $H^{-1}(\Omega)$
estimate following from \eqref{eq:norms}, and completes the proof of
Theorem~\ref{thm:stab}.

\section{Concluding remarks}\label{sec:concl}

\begin{enumerate}
\item[\textup{(i)}] The restriction $n\geq3$ enters the Sobolev
estimates, the count of the boundary tests in Lemma~\ref{lem:robin-tests},
the bound \eqref{eq:avg-K}, and the low-frequency bound in
Lemma~\ref{lem:split}. For $n=2$, the lattice count gives only about
$t^{1/2}$ test frequencies, and \eqref{eq:avg-K} carries the factor $1+T$.
\item[\textup{(ii)}] We do not address the determination of $q$ from
traces on $\Gamma_0$ only without assuming, as in
\cite[Corollary~1.5]{CMS26}, that the potentials agree near $\Gamma$.
\item[\textup{(iii)}] We do not know whether the constant $1/\pi$ in
\eqref{eq:robin-stab}, given by the arcsine limit of
Lemma~\ref{lem:robin-measure}, is optimal, nor whether the exponent $b$ in
\eqref{eq:stab2} is; for $n=3$ and $r=3/2$, the passage from
\eqref{eq:stab1} to \eqref{eq:stab2} cannot do better, since
$f_h:=h^{-2}\chi_0((\cdot-x_0)/h)$, with $x_0\in\Omega$ and
$0\leq\chi_0\in C_c^\infty(\RR^3)$ not identically zero, has fixed
$L^{3/2}$ norm and $\widehat{f_h}(\xi)=h\,\widehat{\chi_0}(h\xi)e^{-i\xi\cdot x_0}$,
so that $\sup\abs{\widehat{f_h}}\asymp h$, while the substitution
$\eta=h\xi$ gives
$\norm{f_h}_{H^{-1}(\RR^3)}^2=(2\pi)^{-3}h\int_{\RR^3}\abs{\widehat{\chi_0}(\eta)}^2
(h^2+\abs\eta^2)^{-1}\dd\eta\asymp h$. Moreover, if $N_h$ is the
Newtonian potential of $f_h$ and $\zeta\in C_c^\infty(\Omega)$ equals $1$
near $x_0$, then, for small $h$,
$\int f_h\,\zeta N_h\,\dd x=\norm{\nabla N_h}_{L^2(\RR^3)}^2\asymp h$ and
$\norm{\zeta N_h}_{H^1(\Omega)}\leq C\norm{\nabla N_h}_{L^2(\RR^3)}$ by
the Sobolev inequality, so that
$\norm{f_h}_{H^{-1}(\Omega)}\gtrsim h^{1/2}$.
Whether square-summable trace differences on $\Gamma_0$ are compatible
with $\alpha\ne\tal$ on $\Gamma_0$ is open outside the cases excluded by
Corollary~\ref{cor:robin} and Remark~\ref{rem:robin}(i).
\item[\textup{(iv)}] Lemmas~\ref{lem:robin-layer}
and~\ref{lem:robin-diagonal} hold for any two coefficient pairs. For
$(\tq,\tal)=(0,0)$, $\widetilde M_t$ is the compressed Neumann-to-Dirichlet
map $M_t^0$ of $-\Delta+t^2$, and \eqref{eq:robin-diagonal} with
$\xi_t:=(t^{1/4},0,\ldots,0)$ gives the reconstruction formula
\[
\int_{\Gamma_0}\alpha G^2\,\dd\sigma
=-\lim_{t\to\infty}t^2\ps{(M_t-M_t^0)g_{\xi_t}}{g_{\xi_t}}_0 ,
\]
where $\ps{M_tg}{g}_0$ is given by the data on $\Gamma_0$ through
\eqref{eq:robin-quadratic}. It requires the complete data
$(\lambda_k,\psi_{k|\Gamma_0})_{k\geq1}$ on $\Gamma_0$ and gives no rate.
\end{enumerate}

\end{document}